\documentclass[11pt,a4paper]{article}
\usepackage[T1]{fontenc}
\usepackage{amsmath,amssymb,amsthm,mathtools,mathrsfs}
\usepackage[left=26mm,right=26mm,top=26mm,bottom=27mm]{geometry}
\usepackage{microtype,enumitem,fancyhdr}
\usepackage[hidelinks,pdfstartview=Fit]{hyperref}
\hypersetup{pdftitle={Linear Hamiltonian Theory and a Local Variational Principle for the Nonlinear Stability of Rotating Gaseous Stars},
pdfauthor={Yucong Wang},pdfsubject={Linear Hamiltonian theory and nonlinear orbital stability for the Euler--Poisson system}}
\numberwithin{equation}{section}
\allowdisplaybreaks[2]
\newtheorem{theorem}{Theorem}[section]
\newtheorem{proposition}[theorem]{Proposition}
\newtheorem{lemma}[theorem]{Lemma}
\newtheorem{corollary}[theorem]{Corollary}
\theoremstyle{definition}
\newtheorem{definition}[theorem]{Definition}
\theoremstyle{remark}
\newtheorem{remark}[theorem]{Remark}
\newcommand{\R}{\mathbb R}
\newcommand{\dd}{\,\mathrm d}
\newcommand{\eps}{\varepsilon}
\newcommand{\supp}{\operatorname{supp}}
\newcommand{\spn}{\operatorname{span}}
\newcommand{\cA}{\mathcal A}
\newcommand{\cB}{\mathcal B}
\newcommand{\cD}{\mathcal D}
\newcommand{\cE}{\mathcal E}
\newcommand{\cF}{\mathcal F}
\newcommand{\cK}{\mathcal K}
\newcommand{\cO}{\mathcal O}
\newcommand{\cQ}{\mathcal Q}
\newcommand{\cR}{\mathcal R}
\newcommand{\cS}{\mathcal S}
\newcommand{\cT}{\mathcal T}
\newcommand{\cX}{\mathcal X}
\newcommand{\la}{\langle}
\newcommand{\ra}{\rangle}
\newcommand{\ind}{\mathbf1}

\newcommand{\dist}{\operatorname{dist}}
\title{Linear Hamiltonian Theory and a Local Variational Principle for the Nonlinear Stability of Rotating Gaseous Stars}
\author{Yucong Wang}
\date{}
\begin{document}
\thispagestyle{plain}
\begin{center}
{\Large\bfseries Linear Hamiltonian Theory and a Local Variational Principle\\[3pt] for the Nonlinear Stability of Rotating Gaseous Stars\par}
\vspace{0.9em}
{\large Yucong Wang\textsuperscript{1,2}\par}
\vspace{0.6em}
{\small
\textsuperscript{1}School of Mathematics and Computational Science, Xiangtan University,\\
Xiangtan, Hunan 411105, China\\[3pt]
\textsuperscript{2}Hunan Research Center of the Basic Discipline, Fundamental Algorithmic Theory\\
and Novel Computational Methods, Xiangtan University, Xiangtan, Hunan 411105, China\\[5pt]
Corresponding author\quad Yucong Wang\quad
\href{mailto:yucongwang666@163.com}{\texttt{yucongwang666@163.com}}\par}
\end{center}

\medskip
\noindent\textbf{Abstract}\quad We use linear Hamiltonian theory to establish a local variational principle for rotating gaseous stars governed by the Euler--Poisson system. At fixed density, we minimize the rotational kinetic energy subject to a prescribed distribution of specific angular momentum. The second variation of the reduced energy coincides with the quadratic form governing axisymmetric spectral stability. We assume that this form is nonnegative with kernel spanned by the vertical translation mode and that a variational inequality holds in the vacuum. We then obtain a local energy bound modulo vertical translations and conditional nonlinear orbital stability under axisymmetric perturbations. For weak solutions satisfying the energy inequality, we characterize orbital stability even when the distribution of specific angular momentum varies in time. Our one-sided criterion integrates the excess mass below each threshold over the equilibrium range. Applications include slowly rotating white dwarfs and polytropes. For rigidly rotating polytropes, the stability interval we obtain below the critical exponent has width proportional to the square of the angular velocity.

\medskip
\noindent\textbf{Keywords}\quad Euler--Poisson equations, linear Hamiltonian theory, local variational principle, nonlinear orbital stability, rotating gaseous stars, specific angular momentum

\smallskip
\noindent\textbf{MSC 2020}\quad 35B35, 35Q31, 76N10, 85A30

\section{Introduction}\label{sec:intro}
We consider the three-dimensional Euler--Poisson system for a self-gravitating barotropic gas
\begin{equation}\label{eq:EP}
\begin{cases}
\partial_t\rho+\nabla\cdot(\rho \boldsymbol{u})=0,\\
\partial_t(\rho \boldsymbol{u})+\nabla\cdot(\rho \boldsymbol{u}\otimes \boldsymbol{u})+\nabla P(\rho)=-\rho\nabla V,\\
\Delta V=4\pi\rho,\qquad \displaystyle\lim_{|\boldsymbol{x}|\to\infty}V(t,\boldsymbol{x})=0.
\end{cases}
\end{equation}
Here~$t>0$ denotes time and~$\boldsymbol{x}\in\R^3$ denotes position. The density is~$\rho\ge0$, the velocity is~$\boldsymbol{u}\in\R^3$, and~$P$ is the pressure law. The gravitational constant is normalized to one, so
\begin{equation*}
V_\rho(\boldsymbol{x})=-\int_{\R^3}\frac{\rho(\boldsymbol{y})}{|\boldsymbol{x}-\boldsymbol{y}|}\dd \boldsymbol{y}.
\end{equation*}
We consider axisymmetric steady states of the form
\begin{equation}\label{eq:starintro}
Z_0=(\rho_0,\boldsymbol{u}_0),\qquad
\rho_0=\rho_0(r,z),\qquad \boldsymbol{u}_0=r\omega_0(r)\boldsymbol{e}_\theta,
\end{equation}
where~$(r,\theta,z)$ are cylindrical coordinates and~$(\boldsymbol{e}_r,\boldsymbol{e}_\theta,\boldsymbol{e}_z)$ is the associated orthonormal frame. The angular velocity~$\omega_0$ depends only on the cylindrical radius.

We study the nonlinear stability of a given equilibrium~\eqref{eq:starintro} under perturbations that are axisymmetric about the same axis. The slowly rotating stars in Sect.~\ref{sec:applications} are obtained by continuation from spherical equilibria. Whether these stars minimize the total energy requires a separate argument. We ask when the quadratic form governing axisymmetric spectral stability yields a local lower bound on the energy excess modulo vertical translations.

Lin and Zeng~\cite{LZ} developed a theory of separable linear Hamiltonian systems and used it to prove a turning point principle for nonrotating stars. Lin and Wang~\cite{LW} applied this theory to rotating stars satisfying a Rayleigh condition. They reduced axisymmetric spectral stability to the nonnegativity of a quadratic form on mass-preserving density perturbations. They also related the linearized constraints to local energy minimization at fixed generalized angular momenta and distinguished branches with a prescribed distribution of specific angular momentum from those with a prescribed angular velocity.

For nonrotating stars, Lin, Wang, and Zhu~\cite{LWZ} used a dual functional to derive a local energy bound and conditional nonlinear stability from a noncritical linear stability criterion. For rigidly rotating polytropes, Wang~\cite{Wang26} proved spectral stability at and just below the critical exponent and identified control of the distribution of specific angular momentum as an obstacle to proving nonlinear stability. Cheng, Lin, and Wang~\cite{CLW} compared the inviscid and viscous stability criteria at fixed total angular momentum.

In the variational approach, Rein~\cite{Rein} proved nonlinear stability of nonrotating stars by minimizing the energy at fixed mass. For rotating stars, Luo and Smoller~\cite{LS08,LS09} used compactness of minimizing sequences up to vertical translations to prove stability of global minimizers of a reduced energy. Auchmuty and Beals~\cite{AB} derived the equilibrium conditions from local minimality, and McCann~\cite{McC} constructed local minimizers for rotating binary stars at fixed total angular momentum.

Write~$j=ru_\theta$ for the specific angular momentum and~$m_\rho(r)$ for the mass inside the cylinder of radius~$r$. In the variational problem of Auchmuty and Beals~\cite{AB}, the prescribed profile~$L$ enters through the relation~$j^2=L(m_\rho(r))$. Luo and Smoller~\cite{LS09} assumed that both~$j$ and~$m_\rho(r)$ are conserved along particle paths, so the relation persists if it holds initially. For the Euler--Riesz system, Charles~\cite{Charles} proved stability of a global minimizer that is unique up to vertical translations. Chen and Yuan~\cite{CY} obtained finite-time relative entropy estimates about a given rotating star. Both results require a prescribed relation between~$j$ and~$m_\rho(r)$ throughout the motion.

In the local variational problem, we impose the generalized angular momentum constraints on finite perturbations by fixing the total mass and the distribution of~$j$ with respect to the mass measure~$\rho\dd \boldsymbol{x}$. A smooth axisymmetric flow preserves this distribution even when the ordering of particles by cylindrical radius changes. For each density, we minimize rotational kinetic energy over all assignments of~$j$ with this distribution. The minimum occurs precisely when larger values of~$j$ are assigned to larger radii (Lemma~\ref{lem:sorting}). Thus the pointwise relation~$j^2=L(m_\rho(r))$ characterizes equality in the rotational energy bound. By retaining the excess over the minimum, we allow~$j$ to vary along a cylinder.

We prove that the second variation of the reduced energy coincides with the quadratic form in the linear Hamiltonian theory of Lin and Wang. The identity holds for smooth axisymmetric density perturbations of zero mass with compact support inside the star. We assume that the form is nonnegative and that its kernel is spanned by the vertical translation mode. A variational inequality in the vacuum controls the energy cost of placing mass outside the star. We prove that near the given equilibrium the energy excess is at least a fixed positive multiple of the orbital relative energy. Thus the translates of the equilibrium are the only minimizers in this neighborhood, even when global minimality is unknown.

We assume that the pressure satisfies
\begin{equation}\label{eq:P}
P\in C^1([0,\infty)),\qquad P(0)=0,\qquad P'(s)>0\quad(s>0),
\end{equation}
and that there are constants~$k_0,k_\infty>0$ and exponents
\begin{equation}\label{eq:gammas}
\frac65<\gamma_0<2,\qquad \gamma_\infty>\frac65
\end{equation}
such that
\begin{equation}\label{eq:asymptotic}
\lim_{s\downarrow0}s^{1-\gamma_0}P'(s)=k_0,
\qquad
\lim_{s\to\infty}s^{1-\gamma_\infty}P'(s)=k_\infty.
\end{equation}
Define the internal energy density by
\begin{equation}\label{eq:Phi}
\Phi(s)=\int_0^s\int_0^q\frac{P'(v)}v\dd v\dd q.
\end{equation}
Then
\begin{equation}\label{eq:Phiidentities}
\Phi(0)=\Phi'(0)=0,\qquad
\Phi''(s)=\frac{P'(s)}s>0\ (s>0),\qquad s\Phi'(s)-\Phi(s)=P(s).
\end{equation}
The function~$\Phi$ is comparable to~$s^{\gamma_0}$ near zero and to~$s^{\gamma_\infty}$ at infinity. Let
\begin{equation}\label{eq:p}
p=\min\{\gamma_0,\gamma_\infty\}.
\end{equation}
Then~$6/5<p<2$, and finite mass and internal energy imply~$\rho\in L^1\cap L^p$.

Fix a total mass~$M>0$. For an axisymmetric density of mass~$M$, let
\begin{equation}\label{eq:cylmass}
m_\rho(r)=\int_{\{\boldsymbol{x}:r(\boldsymbol{x})<r\}}\rho(\boldsymbol{x})\dd \boldsymbol{x}
=2\pi\int_0^r s\int_\R\rho(s,z)\dd z\dd s.
\end{equation}
We include the factor~$2\pi$ in the cylindrical mass throughout. For a signed axisymmetric function~$f\in L^1(\R^3)$, we write
\begin{equation*}
m_f(r)=\int_{\{\boldsymbol{x}:r(\boldsymbol{x})<r\}}f(\boldsymbol{x})\dd \boldsymbol{x}.
\end{equation*}
The change to a monotone mass coordinate below applies only to nonnegative densities, since~$m_f$ can decrease for signed~$f$. Let~$L$ satisfy
\begin{equation}\label{eq:L}
\begin{gathered}
L\in C([0,M])\cap C^1((0,M)),\qquad L(0)=0,\\
L'(s)>0\quad(0<s<M),\qquad
L'(s)\le C_Ls\quad(0<s<s_0)
\end{gathered}
\end{equation}
for some~$s_0\in(0,M)$ and~$C_L>0$. Set
\begin{equation}\label{eq:JF}
J(s)=\sqrt{L(s)},\qquad F(s)=\int_0^s L(q)\dd q.
\end{equation}
Thus~$J$ is continuous and strictly increasing, and~$F$ is strictly convex. We allow~$L'(s)$ to be unbounded as~$s\uparrow M$. This singularity occurs for rigidly rotating stars, as we show in Sect.~\ref{subsec:rigid}.

Let~$\rho_0\in C_c^1(\R^3)$ be nonnegative, nonzero, and axisymmetric, with
\begin{equation*}
\int_{\R^3}\rho_0\dd \boldsymbol{x}=M,\qquad \Omega=\{\boldsymbol{x}:\rho_0(\boldsymbol{x})>0\}.
\end{equation*}
Write
\begin{equation}\label{eq:steadydata}
\begin{gathered}
m_0=m_{\rho_0},\qquad j_0(r)=J(m_0(r)),\qquad\nu_0(r)=\frac{j_0(r)}r,\qquad \boldsymbol{u}_0=\nu_0\boldsymbol{e}_\theta,\\
V_0=V_{\rho_0},\qquad
\Psi_0(r)=\int_r^\infty\frac{L(m_0(s))}{s^3}\dd s.
\end{gathered}
\end{equation}
The potential~$\Psi_0$ represents the first variation of the reduced rotational energy~\cite{AB}. We extend~$j_0$ and~$\nu_0$ into the vacuum by~\eqref{eq:steadydata}. Since~$m_0(r)=O(r^2)$ and~$L(s)=O(s^2)$ near zero, $\nu_0(r)=O(r)$ and we set~$\boldsymbol{u}_0=0$ on the axis. We assume that there exists a single constant~$\lambda_0<0$ such that
\begin{equation}\label{eq:W}
W_0(\boldsymbol{x}):=\Phi'(\rho_0(\boldsymbol{x}))+V_0(\boldsymbol{x})+\Psi_0(r(\boldsymbol{x}))-\lambda_0
\begin{cases}
=0,&\boldsymbol{x}\in\Omega,\\
\ge0,&\boldsymbol{x}\notin\Omega.
\end{cases}
\end{equation}
Condition~\eqref{eq:W} is the variational inequality satisfied by the minimizers in~\cite{AB,LS09}. Inside~$\Omega$, differentiation gives the steady Euler--Poisson equation
\begin{equation*}
\nabla\Phi'(\rho_0)+\nabla V_0=\frac{j_0^2}{r^3}\boldsymbol{e}_r.
\end{equation*}
Nonlinear perturbations may place mass in the vacuum. The exterior inequality in~\eqref{eq:W} controls this contribution to first order and is separate from the interior linear stability criterion. In Sect.~\ref{subsec:exterior}, we verify this inequality for a class of slowly rotating stars.

Let
\begin{equation}\label{eq:X}
w=\Phi''(\rho_0),\qquad
\cX=L^2_{\rm ax}(\Omega,w\dd \boldsymbol{x}),\qquad
h=\partial_z\rho_0.
\end{equation}
We assume~$0\ne h\in\cX$. Every~$f\in\cX$ is extended by zero outside~$\Omega$. Define
\begin{equation*}
I_0=\{r>0:0<m_0(r)<M\}
\end{equation*}
and the mass-preserving form domain
\begin{equation}\label{eq:T}
\cT_L=\left\{f\in\cX:\int_\Omega f\dd \boldsymbol{x}=0,\quad
\int_{I_0}\frac{L'(m_0(r))m_f(r)^2}{r^3}\dd r<\infty\right\}.
\end{equation}
For~$f\in\cT_L$, let
\begin{equation}\label{eq:Q}
\cQ(f)=\int_\Omega wf^2\dd \boldsymbol{x}
+\int_{I_0}\frac{L'(m_0(r))m_f(r)^2}{r^3}\dd r
-\frac1{4\pi}\|\nabla V_f\|_2^2.
\end{equation}
We set the rotational integrand equal to zero outside~$I_0$. Indeed, a mass-preserving perturbation supported in~$\Omega$ satisfies~$m_f(r)=0$ wherever~$m_0(r)=0$ or~$m_0(r)=M$. No value is assigned to~$L'(M)$ when this derivative is singular.

Our nondegenerate stability assumption is
\begin{equation}\label{eq:ND}
\cQ(f)\ge0\quad(f\in\cT_L),\qquad
\{f\in\cT_L:\cQ(f)=0\}=\spn\{h\}.
\end{equation}
We derive a quantitative lower bound for the nonlinear energy from~\eqref{eq:ND} and compactness of the normalized gravitational fields, without assuming a coercivity constant for~$\cQ$.

To compare~\eqref{eq:Q} with the quadratic form of Lin and Wang~\cite{LW}, put~$R_c=\sup_{\boldsymbol{x}\in\Omega}r(\boldsymbol{x})$. For this comparison, we assume that the column density~$\Sigma_0(r)=\int_\R\rho_0(r,z)\dd z$ is positive for every~$0<r<R_c$. On this interval the Rayleigh discriminant is
\begin{equation}\label{eq:Rayleigh}
\Upsilon(r)=\frac{\partial_r j_0(r)^2}{r^3}
=\frac{2\pi L'(m_0(r))\Sigma_0(r)}{r^2}.
\end{equation}
Consequently, the rotational term in their quadratic form is exactly
\begin{equation}\label{eq:normalization}
2\pi\int_{I_0}\frac{\Upsilon(r)}{r\Sigma_0(r)}
\left(\frac{m_f(r)}{2\pi}\right)^2\dd r
=\int_{I_0}\frac{L'(m_0(r))m_f(r)^2}{r^3}\dd r.
\end{equation}
Under the hypotheses of Lin and Wang~\cite{LW}, the first condition in~\eqref{eq:ND} is equivalent to axisymmetric spectral stability. The second excludes all zero modes of the constrained form except vertical translation.

Let~$\cA_{M,J}$ consist of the axisymmetric states~$Z=(\rho,\boldsymbol{u})$ satisfying
\begin{equation}\label{eq:admissible}
\rho\ge0,\qquad\int_{\R^3}\rho\dd \boldsymbol{x}=M,\qquad
\int_{\R^3}\Phi(\rho)\dd \boldsymbol{x}+\int_{\R^3}\rho|\boldsymbol{u}|^2\dd \boldsymbol{x}<\infty,
\end{equation}
and
\begin{equation}\label{eq:Casimir}
\int_{\R^3}\rho(\boldsymbol{x})b(j(\boldsymbol{x}))\dd \boldsymbol{x}=\int_0^M b(J(s))\dd s
\quad\hbox{for every }b\in C_b(\R).
\end{equation}
Velocities that agree~$\rho\dd \boldsymbol{x}$-almost everywhere define the same state. Condition~\eqref{eq:Casimir} fixes the distribution of~$j$ with respect to mass and hence fixes all generalized angular momenta. In particular, $0\le j\le J(M)$ almost everywhere with respect to~$\rho\dd \boldsymbol{x}$. For smooth axisymmetric solutions, this distribution is conserved because~$j$ is transported along particle trajectories~\cite{LW}.

The total energy is
\begin{equation}\label{eq:E}
\cE(Z)=\int_{\R^3}\Phi(\rho)\dd \boldsymbol{x}+\frac12\int_{\R^3}\rho|\boldsymbol{u}|^2\dd \boldsymbol{x}
-\frac1{8\pi}\|\nabla V_\rho\|_2^2.
\end{equation}
The minimum rotational energy at the given density, the meridional kinetic energy, and the excess rotational energy are given, respectively, by
\begin{align}
\cR(\rho)&=\int_0^\infty\frac{F(m_\rho(r))}{r^3}\dd r,\label{eq:R}\\
\cK(Z)&=\frac12\int_{\R^3}\rho(u_r^2+u_z^2)\dd \boldsymbol{x},\label{eq:K}\\
\cS(Z)&=\frac12\int_{\R^3}\rho\frac{j^2}{r^2}\dd \boldsymbol{x}-\cR(\rho).\label{eq:S}
\end{align}
By Lemma~\ref{lem:sorting}, $\cR(\rho)$ is finite on~$\cA_{M,J}$ and~$\cS(Z)\ge0$, with equality precisely when~$j=J(m_\rho(r))$ almost everywhere with respect to~$\rho\dd \boldsymbol{x}$.

Replacing the kinetic energy in~\eqref{eq:E} by~$\cR(\rho)$ gives the reduced energy~$\cF(\rho)$ in~\eqref{eq:reduced}. For~$Z\in\cA_{M,J}$ and any smooth axisymmetric~$f$ compactly supported in~$\Omega$ with~$\int_\Omega f\dd \boldsymbol{x}=0$, we have
\begin{equation*}
\cE(Z)=\cF(\rho)+\cK(Z)+\cS(Z),\qquad
\left.\frac{\dd^2}{\dd s^2}\cF(\rho_0+sf)\right|_{s=0}=\cQ(f)\,.
\end{equation*}
The first identity follows from~\eqref{eq:R}--\eqref{eq:S}. By adding~\eqref{eq:hessian1}--\eqref{eq:hessian3}, we obtain the second identity. In particular, the second variation of~$\cR$ gives precisely the rotational term~\eqref{eq:normalization} in the linear Hamiltonian criterion.

With~$\delta\rho=\rho-\rho_0$, define
\begin{align}
B_\Phi(\rho)&=\int_{\R^3}\big[\Phi(\rho)-\Phi(\rho_0)-\Phi'(\rho_0)\delta\rho\big]\dd \boldsymbol{x},\label{eq:BP}\\
B_R(\rho)&=\int_0^\infty
\frac{F(m_\rho)-F(m_0)-L(m_0)(m_\rho-m_0)}{r^3}\dd r,\label{eq:BR}\\
B_W(\rho)&=\int_{\R^3} W_0\rho\dd \boldsymbol{x},\qquad
\Theta(\rho)=\frac1{8\pi}\|\nabla V_\rho-\nabla V_0\|_2^2,\label{eq:BW}\\
A(Z)&=B_\Phi(\rho)+B_R(\rho)+B_W(\rho)+\cK(Z)+\cS(Z),\label{eq:A}\\
\cD(Z)&=A(Z)+\Theta(\rho).\label{eq:D}
\end{align}
Every term in~$A$ is nonnegative. These definitions yield the exact identity
\begin{equation}\label{eq:energyid}
\cE(Z)-\cE(Z_0)=A(Z)-\Theta(\rho)=\cD(Z)-2\Theta(\rho),
\end{equation}
proved in Proposition~\ref{prop:identity}.

For~$a\in\R$, set~$\tau_a f(r,z)=f(r,z-a)$ and let
\begin{equation*}
\cO=\{\tau_a Z_0:a\in\R\}.
\end{equation*}
The subscript~$a$ indicates that the reference state in the preceding quantities is replaced by~$\tau_a Z_0$. Define the orbital relative energy
\begin{equation}\label{eq:orbital}
d(Z,\cO)=\inf_{a\in\R}\cD_a(Z).
\end{equation}
To relate the orbital relative energy to convergence of the density and velocity, we introduce the following metric. For two states of finite mass, internal energy, and kinetic energy, set
\begin{equation}\label{eq:metric}
\begin{aligned}
d_E(Z,Z')={}&\|\rho-\rho'\|_1+\|\rho-\rho'\|_p
+\|\sqrt\rho\,\boldsymbol{u}-\sqrt{\rho'}\,\boldsymbol{u}'\|_2\\
&+\left|\int_{\R^3}\Phi(\rho)\dd \boldsymbol{x}-\int_{\R^3}\Phi(\rho')\dd \boldsymbol{x}\right|,
\end{aligned}
\end{equation}
where~$p$ is given by~\eqref{eq:p}, and set
\begin{equation}\label{eq:metricorb}
d_{E,\cO}(Z)=\inf_{a\in\R}d_E(Z,\tau_aZ_0).
\end{equation}
Proposition~\ref{prop:topology} proves that~$d$ and~$d_{E,\cO}$ define the same neighborhoods of the orbit on~$\cA_{M,J}$. We keep the pressure law and the profile~$L$ fixed when choosing the constants below.

\begin{theorem}[Local variational principle]\label{thm:local}
Assume~\eqref{eq:P}--\eqref{eq:asymptotic} and~\eqref{eq:L}. Let~$\rho_0\in C_c^1(\R^3)$ be nonnegative, axisymmetric, and of mass~$M>0$, with~$Z_0$, $\Omega$, $w$, and~$h$ as above. Assume~\eqref{eq:W} for a single constant~$\lambda_0<0$, $0\ne h\in\cX$, and~\eqref{eq:ND} on the domain~\eqref{eq:T}. There exist~$r_*>0$ and~$c_*>0$, depending on~$Z_0$, such that
\begin{equation}\label{eq:coercivity}
c_*d(Z,\cO)\le\cE(Z)-\cE(Z_0)\le d(Z,\cO)
\end{equation}
whenever~$Z\in\cA_{M,J}$ and~$d(Z,\cO)\le r_*$. In particular, $Z_0$ is a strict local energy minimizer on~$\cA_{M,J}$ modulo vertical translations.
\end{theorem}
To prove the lower bound in Theorem~\ref{thm:local}, it suffices to consider states that minimize the kinetic energy at fixed density. For~$Z\in\cA_{M,J}$ set~$Z^\sharp=(\rho,\boldsymbol{u}^\sharp)$, where~$\boldsymbol{u}^\sharp=J(m_\rho(r))\boldsymbol{e}_\theta/r$ for~$r>0$ and~$\boldsymbol{u}^\sharp=0$ on the axis. Since~$b\circ J$ is bounded on~$(0,M)$, applying~\eqref{eq:masschange} with~$R=\infty$ gives~\eqref{eq:Casimir} for~$Z^\sharp$. By Lemma~\ref{lem:sorting} applied to~$Z$, we have~$\frac12\int_{\R^3}\rho|\boldsymbol{u}^\sharp|^2\dd \boldsymbol{x}=\cR(\rho)<\infty$. Thus~$Z^\sharp\in\cA_{M,J}$ and~$\cK(Z^\sharp)=\cS(Z^\sharp)=0$.

Since~$Z$ and~$Z^\sharp$ have the same density, $\cD_a(Z)=\cD_a(Z^\sharp)+\cK(Z)+\cS(Z)$ for every~$a$. The last two terms are independent of~$a$. Taking the infimum over~$a$ and using~\eqref{eq:orbital} and~\eqref{eq:E}--\eqref{eq:S}, we obtain
\begin{equation*}
d(Z,\cO)-d(Z^\sharp,\cO)=\cE(Z)-\cE(Z^\sharp)=\cK(Z)+\cS(Z).
\end{equation*}
In particular, if~$\rho=\rho_0$ and~$u_r=u_z=0$, then~$Z^\sharp=Z_0$ and~$d(Z,\cO)=\cS(Z)$. This quantity is strictly positive whenever~$j\ne j_0$ on a set of positive mass.

Fix~$r_*>0$ and~$0<c_*\le1$. The lower bound in~\eqref{eq:coercivity} is equivalent to the same bound for all comparison states~$Z^\sharp$. Indeed, suppose it holds for these states. If~$d(Z,\cO)\le r_*$, then~$d(Z^\sharp,\cO)\le d(Z,\cO)\le r_*$, so
\begin{equation*}
\cE(Z)-\cE(Z_0)\ge c_*d(Z^\sharp,\cO)+\cK(Z)+\cS(Z)\ge c_*d(Z,\cO).
\end{equation*}
On each nonempty level~$d(Z,\cO)=s$ with~$0<s\le r_*$, the energy exceeds the minimum by at least~$c_*s$. Consequently, the only minimizers in this neighborhood are the translates of~$Z_0$, and every minimizing sequence approaches~$\cO$ (Corollary~\ref{cor:restricted}).

For the time-dependent problem, we use the representative of the density that is continuous in time in the sense of distributions. An admissible solution in Definition~\ref{def:solution} is an axisymmetric finite-energy weak solution that stays in~$\cA_{M,J}$ and satisfies
\begin{equation}\label{eq:timeassumptions}
\begin{gathered}
t\longmapsto \int_{\R^3}\rho(t)\varphi\dd \boldsymbol{x}\ \text{is continuous for each }\varphi\in C_c^\infty(\R^3),\\
\cE(Z(t))\le\cE(Z(0))\qquad(0\le t<T).
\end{gathered}
\end{equation}
The distribution constraint and the energy bound are imposed at every time. The continuity equation then gives a H\"older estimate in time for the gravitational field.

\begin{theorem}[Conditional nonlinear stability]\label{thm:nonlinear}
Under the assumptions of Theorem~\ref{thm:local}, let~$0<c_*\le1$ and~$r_*>0$ be as in~\eqref{eq:coercivity}. If~$Z$ is an admissible solution on~$[0,T)$ and~$d(Z(0),\cO)<c_*r_*$, then we have
\begin{equation}\label{eq:stability}
\sup_{0\le t<T}d(Z(t),\cO)\le c_*^{-1}d(Z(0),\cO).
\end{equation}
Let~$D(Z)$ denote either~$d(Z,\cO)$ or the distance~$d_{E,\cO}(Z)$ defined in~\eqref{eq:metricorb}. For any~$\eps>0$, there exists~$\delta>0$ independent of~$T$ such that the following holds for any admissible solution~$Z$ on~$[0,T)$. If~$D(Z(0))<\delta$, then we have
\begin{equation*}
\sup_{0\le t<T}D(Z(t))<\eps .
\end{equation*}
\end{theorem}

Theorem~\ref{thm:nonlinear} allows jumps in the total energy. The estimate holds throughout the interval of existence. In particular, it holds for all time if the admissible solution is global.

We next ask how much the distribution of specific angular momentum may change without destroying orbital stability. For each threshold~$s$, we measure the excess mass in the region~$\{j\le s\}$ relative to the equilibrium. For an axisymmetric state~$Z$ satisfying~\eqref{eq:admissible}, let
\begin{equation}\label{eq:shortfall}
N_Z(s)=\int_{\{j\le s\}}\rho\dd\boldsymbol{x},\qquad
\Delta_J(Z)=\int_0^{J(M)}[N_Z(s)-J^{-1}(s)]_+\dd s,
\end{equation}
where~$[b]_+=\max\{b,0\}$. By~\eqref{eq:masschange}, we have~$N_{Z_0}(s)=J^{-1}(s)$ for~$0\le s\le J(M)$. Hence only the excess of~$N_Z(s)$ over~$N_{Z_0}(s)$ contributes to~$\Delta_J(Z)$. Since~$0\le N_Z(s)\le M$, this integral is finite even when~$j$ changes sign and is not integrable with respect to~$\rho\dd\boldsymbol{x}$. For example, at fixed density~$\rho_0$, replacing~$j_0$ by~$(1+\alpha)j_0$ with~$\alpha>0$ changes the distribution but leaves~$\Delta_J$ equal to zero.

Let~$Z^{\rm in}$ be an axisymmetric initial state satisfying~\eqref{eq:admissible}. We consider finite-energy weak solutions with axisymmetric representatives specified at every time. We retain the local bounds, the weak equations and the conditions in~\eqref{eq:timeassumptions} required in parts~(i), (ii) and~(iv) of Definition~\ref{def:solution}. We replace part~(iii) by
\begin{equation*}
Z(0)=Z^{\rm in},\qquad Z(t)\ \text{satisfies \eqref{eq:admissible} for every }0\le t<T.
\end{equation*}
Thus we prescribe the total mass at every time and allow the distribution of~$j$ to differ from that in~\eqref{eq:Casimir} both initially and at positive times.

\begin{theorem}[A one-sided criterion for orbital stability]\label{thm:onesided}
Under the assumptions of Theorem~\ref{thm:local}, let~$Z_n$ be such solutions on~$[0,T_n)$, where~$0<T_n\le\infty$, and suppose that~$d_{E,\cO}(Z_n(0))\to0$. Then we have
\begin{equation}\label{eq:onesided}
\sup_{0\le t<T_n}d_{E,\cO}(Z_n(t))\longrightarrow0
\quad\text{if and only if}\quad
\sup_{0\le t<T_n}\Delta_J(Z_n(t))\longrightarrow0.
\end{equation}
If the momentum representatives are continuous in time in the sense of distributions, then the supremum of~$\Delta_J(Z_n(t))$ in~\eqref{eq:onesided} may be replaced by the essential supremum.
\end{theorem}

In particular, if each solution preserves its own initial distribution of~$j$, then~$d_{E,\cO}(Z_n(t))$ tends to zero uniformly for~$0\le t<T_n$. The initial distributions need not coincide with that of the equilibrium. More generally, it suffices that
\begin{equation*}
N_{Z_n(t)}(s)\le N_{Z_n(0)}(s)+\eta_n
\qquad(0<s<J(M),\ 0\le t<T_n)
\end{equation*}
for some~$\eta_n\downarrow0$. Indeed, $\Delta_J(Z_n(t))\le\Delta_J(Z_n(0))+J(M)\eta_n$, and~\eqref{eq:thresholdcontrol} below gives~$\Delta_J(Z_n(0))\to0$.

For slowly rotating stars with a prescribed distribution of specific angular momentum, Corollary~\ref{cor:turning} verifies the kernel condition wherever the derivative of the mass with respect to the central density is positive. For white dwarfs and polytropes, we also give criteria in terms of the rotation rate. The white dwarf pressure law is
\begin{equation}\label{eq:white}
P'(s)=\frac{a s^{2/3}}{\sqrt{1+b s^{2/3}}},\qquad P(0)=0,\qquad a,b>0 .
\end{equation}

To prescribe the distribution of specific angular momentum, we use a profile~$j_*(s,q)$ depending on the cylindrical mass~$s$ and the total mass~$q$. For some~$0<\nu<1$ we require
\begin{equation}\label{eq:jstar}
\begin{gathered}
j_*\in C_{\rm loc}^{1,\nu}([0,\infty)\times(0,\infty)),\quad
j_*(0,q)=\partial_1j_*(0,q)=0,\\
j_*(s,q)>0,\qquad \partial_1(j_*^2)(s,q)>0\quad(0<s<q).
\end{gathered}
\end{equation}
In equilibrium, $j_*(s,q)=s^2$ gives~$j(r)=\epsilon m_\rho(r)^2$ with rotation parameter~$\epsilon>0$.

\begin{corollary}\label{cor:models}
Fix a compact interval~$I\subset(0,\infty)$ of central densities. Consider the branches of slowly rotating stars constructed in Proposition~\ref{prop:branch} from the spherical equilibria. In each case below, the conclusions of Theorems~\ref{thm:local} and~\ref{thm:nonlinear} hold at every~$\mu\in I$ for all sufficiently small~$\epsilon>0$.
\begin{enumerate}[label=\textup{(\roman*)},leftmargin=2.6em]
\item For the white dwarf law~\eqref{eq:white} or~$P(s)=ks^\gamma$, $k>0$, $4/3<\gamma<2$, one may take rigid rotation~$j=\epsilon r^2$ in the fluid or prescribe~$j=\epsilon j_*(m_\rho,M)$ with~\eqref{eq:jstar}.
\item For rigid rotation with~$P(s)=ks^\gamma$, $k>0$, there exist~$c_I,\epsilon_I>0$, depending on~$k$ and~$I$, such that the conclusions hold whenever
\begin{equation}\label{eq:interval}
0<\epsilon<\epsilon_I,\qquad 4/3-c_I\epsilon^2<\gamma\le4/3 .
\end{equation}
\end{enumerate}
Each star has its own fixed mass and distribution of specific angular momentum.
\end{corollary}
Theorem~\ref{thm:onesided} also applies to each fixed star in Corollary~\ref{cor:models} without any further monotonicity assumption on the angular velocity. The rotation threshold may depend on~$I$, the pressure law, and the prescribed profile. We choose the stability neighborhood separately for each star. The interval in~\eqref{eq:interval} gives a sufficient condition for stability and leaves the location of any transition undetermined.

An expansion along smooth interior perturbations need not hold uniformly on~$\cA_{M,J}$. To prove Theorem~\ref{thm:local}, we recover~$\cQ$ in the limit of a sequence of normalized perturbations. By~\eqref{eq:energyid},
\begin{equation*}
\cE(Z)-\cE(Z_0)=A(Z)-\Theta(\rho),
\end{equation*}
where~$A$ is a sum of nonnegative terms, including the excess rotational energy~$\cS$. We fix the vertical translation by minimizing the norm of the field difference. If local coercivity fails, we can choose a sequence~$Z_n$ approaching~$Z_0$ with~$t_n^2=A(Z_n)>0$ and~$\cE(Z_n)-\cE(Z_0)<t_n^2/n$. For the high-density part~$q_n$ of the perturbation, both the mass and the integral of~$q_n^{\gamma_\infty}$ are~$O(t_n^2)$. Interpolation gives~$\|q_n\|_{6/5}^2=O(t_n^{10/3})$. After division by~$t_n$, the exterior low-density part tends to zero in~$L^{6/5}$ and the truncated interior part is bounded in~$L^2(\Omega)$. Along a subsequence the truncated part converges weakly to~$f\in\cT_L$. Since~$\Theta(\rho_n)/t_n^2>1-1/n$, the strong convergence in~\eqref{eq:compactfield} and the bound~\eqref{eq:lowerlimit} give
\begin{equation*}
\frac1{8\pi}\|\nabla V_f\|_2^2=\lim_{n\to\infty}\frac{\Theta(\rho_n)}{t_n^2}\ge1,\qquad
\frac12\cQ(f)\le1-\frac1{8\pi}\|\nabla V_f\|_2^2\le0\,.
\end{equation*}
By~\eqref{eq:ND}, we have~$f=bh$ for some~$b\in\R$. Then~\eqref{eq:limitphase} gives~$b\|h\|_\cX^2=0$, contradicting~$f\ne0$.

The total energy may jump along a weak solution. We use the continuity equation to prove that the field term~$G(t)=\inf_a\Theta_a(\rho(t))$ is continuous. By~\eqref{eq:phaseidentity} and the energy inequality in~\eqref{eq:timeassumptions}, we have~$d(Z(t),\cO)\le\cE(Z(0))-\cE(Z_0)+2G(t)$, with equality at~$t=0$. If~$d(Z(0),\cO)<c_*r_*$, the local energy gap keeps this bound below~$r_*$. Thus the local bound derived from~\eqref{eq:ND} holds throughout the lifetime of the admissible solution.

Theorem~\ref{thm:onesided} requires a further comparison since the local energy bound assumes the prescribed distribution of~$j$. We move the fluid away from the axis by replacing the cylindrical radius~$r$ with~$\sqrt{r^2+\ell^2}$. This change preserves volume and makes the weight in the rotational energy bounded. We then assign the prescribed angular momenta in increasing order of radius. By~\eqref{eq:layercost}, the increase in rotational energy is at most~$J(M)\Delta_J(Z)/\ell^2$. When~$\Delta_J(Z_n)\to0$, we can let~$\ell$ tend to zero slowly enough for this cost to vanish. The remainder in the same estimate allows us to recover the original azimuthal velocities in the kinetic norm.

The paper is organized as follows. In Sect.~\ref{sec:variational}, we minimize the rotational kinetic energy at fixed density and compute the second variation of the reduced energy. In Sect.~\ref{sec:local}, we prove the local energy bound. In Sect.~\ref{sec:nonlinear}, we prove convergence of the velocities in the weighted kinetic norm, establish orbital stability under the distribution constraint, and derive the one-sided criterion when the distribution varies. In Sects.~\ref{sec:applications} and~\ref{sec:families}, we construct the slowly rotating branches and verify the stability criteria.

\noindent\textbf{Notation.}
Unless otherwise specified, $\|\cdot\|_q$ denotes the norm in~$L^q(\R^3)$. The subscript~$\mathrm{ax}$ denotes axisymmetry. We write~$a\lesssim b$ if~$a\le Cb$ for a constant independent of the limiting parameters, and~$a\asymp b$ for two such bounds in opposite directions. Throughout the paper, $C$ denotes a positive constant that may vary from line to line.

\section{The angular momentum constraint}\label{sec:variational}
At fixed density, we minimize the rotational kinetic energy over all assignments of specific angular momentum with the prescribed distribution. The minimum depends only on the cylindrical mass profile. The convexity of~$F$ gives a nonnegative rotational remainder even when~$L'(s)$ is unbounded as~$s\uparrow M$.

\subsection{Conserved distributions and monotone mass coordinates}
For a smooth axisymmetric solution, the azimuthal equation in~$\{\rho>0,\ r>0\}$ is
\begin{equation*}
\partial_tu_\theta+u_r\partial_ru_\theta+u_z\partial_zu_\theta
+\frac{u_ru_\theta}{r}=0.
\end{equation*}
Multiplication by~$r$ gives
\begin{equation}\label{eq:jtransport}
(\partial_t+u_r\partial_r+u_z\partial_z)j=0.
\end{equation}
For a smooth velocity, the expression~$j=x_1u_2-x_2u_1$ defines a smooth extension of~$j$ across the axis. Multiplying~\eqref{eq:jtransport} by~$\rho b'(j)$ and adding~$b(j)$ times the continuity equation, we obtain
\begin{equation}\label{eq:renormalized}
\partial_t(\rho b(j))+\nabla\cdot(\rho b(j)\boldsymbol{u})=0
\end{equation}
for any differentiable function~$b$ for which all terms are defined. This identity also holds in the vacuum. Under the usual integrability assumptions at infinity, integration over space yields conservation of~$\int_{\R^3}\rho b(j)\dd \boldsymbol{x}$. Thus the flow preserves the constraint~\eqref{eq:Casimir}.

Let~$\mu=\rho\dd \boldsymbol{x}$ with~$\rho\ge0$ and~$\int_{\R^3}\rho\dd \boldsymbol{x}=M$. Write~$m=m_\rho$. Since each cylindrical surface has zero~$\mu$-measure, $m$ is continuous, $m(0)=0$, and~$m(+\infty)=M$. For~$0<s<M$ set~$R_s=\inf\{r:m(r)\ge s\}$. Then~$m(R_s)=s$ and
\begin{equation*}
\mu\{\boldsymbol{x}:m(r(\boldsymbol{x}))<s\}=\mu\{\boldsymbol{x}:r(\boldsymbol{x})<R_s\}=s .
\end{equation*}
In particular, each level set of the mass coordinate has zero~$\mu$-measure. The map
\begin{equation}\label{eq:uniform}
\boldsymbol{x}\longmapsto m_\rho(r(\boldsymbol{x}))
\end{equation}
pushes~$\mu$ forward to Lebesgue measure on~$(0,M)$. For any nonnegative Borel function~$a$ or any~$a\in L^1(0,M)$, we have
\begin{equation}\label{eq:masschange}
\int_{\{r(\boldsymbol{x})<R\}}\rho(\boldsymbol{x})a(m_\rho(r(\boldsymbol{x})))\dd \boldsymbol{x}
=\int_0^{m_\rho(R)}a(s)\dd s,\qquad 0<R\le\infty .
\end{equation}

We apply the layer-cake representation and the bathtub principle~\cite{LL} to the superlevel sets of~$j^2$. We include the equality case for joint measures, which we need to recover the azimuthal velocity in Sect.~\ref{subsec:metric}. In the assertion about joint measures, we keep the same spatial marginal as in the first assertion of the lemma. In particular, there is a competitor of finite rotational energy.

\begin{lemma}\label{lem:sorting}
For any~$Z=(\rho,\boldsymbol{u})\in\cA_{M,J}$, we have
\begin{equation}\label{eq:sort}
\frac12\int_{\R^3}\rho\frac{j^2}{r^2}\dd \boldsymbol{x}
\ge\frac12\int_{\R^3}\rho\frac{L(m_\rho(r))}{r^2}\dd \boldsymbol{x}
=\cR(\rho).
\end{equation}
Equality holds if and only if
\begin{equation}\label{eq:equalitysort}
j(\boldsymbol{x})=J(m_\rho(r(\boldsymbol{x})))\qquad\rho\dd \boldsymbol{x}\text{-almost everywhere}.
\end{equation}
The same minimum and characterization of equality hold for joint measures of position and specific angular momentum with marginals~$\rho\dd \boldsymbol{x}$ and~$J_\#(\dd s|_{(0,M)})$.
\end{lemma}
\begin{proof}
Write~$q(\boldsymbol{x})=1/(2r(\boldsymbol{x})^2)$. For~$0<t<L(M)$, let~$s_t=L^{-1}(t)$. The distribution constraint gives
\begin{equation*}
\mu\{j^2>t\}=M-s_t.
\end{equation*}
Among sets of this mass, the integral of~$q$ is minimized by
\begin{equation*}
A_t^*=\{\boldsymbol{x}:m_\rho(r(\boldsymbol{x}))>s_t\}.
\end{equation*}
Set~$r_t=R_{s_t}$ and~$q_t=1/(2r_t^2)$. The sets~$A_t^*$ and~$\{r>r_t\}$ agree up to a~$\mu$-null set. For any set~$A$ of the same mass,
\begin{equation}\label{eq:bathtub}
\int_{\R^3}(q-q_t)(\ind_A-\ind_{A_t^*})\dd\mu\ge0,
\qquad\int_{\R^3}(\ind_A-\ind_{A_t^*})\dd\mu=0.
\end{equation}
Except on a set of zero~$\mu$-measure, both factors are nonnegative on~$A\setminus A_t^*$ and nonpositive on~$A_t^*\setminus A$. Since~$q=q_t$ only on a cylindrical surface of zero~$\mu$-measure, equality requires~$\mu(A\mathbin{\triangle} A_t^*)=0$. For~$A_t=\{j^2>t\}$, Tonelli's theorem gives
\begin{align*}
\int_{\R^3} qj^2\dd\mu
&=\int_0^{L(M)}\int_{A_t}q\dd\mu\dd t
\ge\int_0^{L(M)}\int_{A_t^*}q\dd\mu\dd t
=\int_{\R^3} q L(m_\rho(r))\dd\mu .
\end{align*}
Since the left-hand side is finite, equality requires that the two inner integrals agree for almost every~$t$. Hence
\begin{equation*}
\int_{\R^3} |j^2-L(m_\rho(r))|\dd\mu
=\int_0^{L(M)}\mu(A_t\mathbin{\triangle} A_t^*)\dd t=0 .
\end{equation*}
Since~$j\ge0$ almost everywhere with respect to~$\mu$, this gives~\eqref{eq:equalitysort}. Conversely, the sorted assignment has the required distribution by~\eqref{eq:masschange} and attains equality.

To compute the minimum, we use~$1/(2r^2)=\int_r^\infty s^{-3}\dd s$, Tonelli's theorem, and~\eqref{eq:masschange} to obtain
\begin{align*}
\frac12\int_{\R^3}\rho\frac{L(m_\rho(r))}{r^2}\dd \boldsymbol{x}
&=\int_0^\infty\frac1{s^3}
\int_{\{r(\boldsymbol{x})<s\}}\rho(\boldsymbol{x})L(m_\rho(r(\boldsymbol{x})))\dd \boldsymbol{x}\dd s\\
&=\int_0^\infty\frac1{s^3}\int_0^{m_\rho(s)}L(v)\dd v\dd s
=\cR(\rho).
\end{align*}
This representation avoids a boundary term at the axis.

Finally, we divide the joint measure by~$M$ and apply the disintegration theorem~\cite{AGS} with respect to the spatial marginal. Write the original measure as~$\mu(\dd \boldsymbol{x})\nu_{\boldsymbol{x}}(\dd j)$ and replace~$\ind_A$ in~\eqref{eq:bathtub} by~$a_t(\boldsymbol{x})=\nu_{\boldsymbol{x}}\{j^2>t\}\in[0,1]$. Since~$\int_{\R^3} a_t\dd\mu=M-s_t$, we have
\begin{equation*}
\int_{\R^3} q(a_t-\ind_{A_t^*})\dd\mu
=\int_{\R^3} |q-q_t|\,|a_t-\ind_{A_t^*}|\dd\mu\ge0 .
\end{equation*}
If the joint measure minimizes the rotational kinetic energy, the right-hand side vanishes for almost every~$t$. Consequently,
\begin{equation*}
\int_{\R^3}\int_{[0,J(M)]}|j^2-L(m_\rho(r))|\dd\nu_{\boldsymbol{x}}(j)\dd\mu(\boldsymbol{x})
=\int_0^{L(M)}\!\!\int_{\R^3}|a_t-\ind_{A_t^*}|\dd\mu\dd t=0.
\end{equation*}
The marginal in~$j$ is supported on~$[0,J(M)]$, so~$\nu_{\boldsymbol{x}}=\delta_{J(m_\rho(r(\boldsymbol{x})))}$ for~$\mu$-almost every~$\boldsymbol{x}$.
\end{proof}

In our notation, the reduced energy of Auchmuty and Beals~\cite{AB} and Luo and Smoller~\cite{LS09} is
\begin{equation}\label{eq:reduced}
\cF(\rho)=\int_{\R^3}\Phi(\rho)\dd \boldsymbol{x}+\cR(\rho)
-\frac1{8\pi}\|\nabla V_\rho\|_2^2
\end{equation}
and Lemma~\ref{lem:sorting} gives the decomposition
\begin{equation}\label{eq:decompE}
\cE(Z)=\cF(\rho)+\cK(Z)+\cS(Z),
\qquad \cK(Z),\cS(Z)\ge0.
\end{equation}
Charles~\cite{Charles} obtained the same difference of rotational energies as in~\eqref{eq:S} and imposed a compatibility condition under which it vanishes. Lemma~\ref{lem:sorting} shows that the distribution constraint alone makes this difference nonnegative.

For a smooth flow with trajectory~$\boldsymbol{X}(t,\boldsymbol{x})$, transport gives~$j(t,\boldsymbol{X}(t,\boldsymbol{x}))=j(0,\boldsymbol{x})$. If the initial data are sorted, equality in~\eqref{eq:sort} at time~$t$ also requires
\begin{equation*}
m_{\rho(t)}(r(\boldsymbol{X}(t,\boldsymbol{x})))=m_{\rho(0)}(r(\boldsymbol{x}))
\end{equation*}
for~$\rho(0,\boldsymbol{x})\dd \boldsymbol{x}$-almost every particle, by strict monotonicity of~$J$. Luo and Smoller~\cite{LS09} imposed this additional transport law on their solutions. Here~$\cS$ measures the excess energy when the two mass coordinates differ.

\subsection{The relative-energy identity}
Since~$\rho_0$ is bounded and compactly supported,
\begin{equation}\label{eq:m0axis}
m_0(r)\le C\min\{r^2,1\}.
\end{equation}
Condition~\eqref{eq:L} implies~$L(s)\le Cs^2$ near zero. Hence
\begin{equation}\label{eq:boundedfields}
\Psi_0\in L^\infty,\qquad
\frac{j_0(r)}{r^2}\in L^\infty(0,\infty),\qquad
\boldsymbol{u}_0\in L^\infty(\R^3).
\end{equation}
The bounds on~$\rho_0$ also imply~$V_0,\nabla V_0\in L^\infty$. The Newtonian potential tends to zero at infinity. Since~$\lambda_0<0$ and~$\Psi_0\ge0$, there are~$R_0,c_0>0$ such that
\begin{equation}\label{eq:exteriorgap}
W_0(\boldsymbol{x})\ge c_0\qquad(|\boldsymbol{x}|>R_0).
\end{equation}
Moreover, $w\ge c>0$ on~$\Omega$, since~$\Phi''(s)\asymp s^{\gamma_0-2}$ at zero. In particular, $w^{-1}$ is bounded and~$\cX$ embeds continuously into~$L^2(\Omega)$.

For signed~$f\in L^{6/5}(\R^3)$, $V_f$ denotes the unique solution of~$\Delta V_f=4\pi f$ in~$\dot H^1(\R^3)\subset L^6(\R^3)$, where~$\dot H^1$ is the completion of~$C_c^\infty(\R^3)$ in the gradient norm. This solution agrees almost everywhere with the Newtonian convolution. Indeed, for~$\varphi\in C_c^\infty$,
\begin{equation*}
4\pi\left|\int_{\R^3} f\varphi\dd \boldsymbol{x}\right|
\le4\pi\|f\|_{6/5}\|\varphi\|_6
\le C\|f\|_{6/5}\|\nabla\varphi\|_2 .
\end{equation*}
The Riesz representation theorem gives a weak solution~$V_f$. Approximating~$f$ by smooth compactly supported functions identifies this solution with the Newtonian convolution in the sense of distributions. Testing against~$V_f$ gives
\begin{equation}\label{eq:fieldestimate}
\|\nabla V_f\|_2\le C\|f\|_{6/5},\qquad
\frac1{4\pi}\|\nabla V_f\|_2^2=-\int_{\R^3} fV_f\dd \boldsymbol{x}.
\end{equation}
Thus the energy is finite on the admissible set.

For nonrotating stars, Rein~\cite{Rein} separated the field term as in~\eqref{eq:energyid}. For rotating polytropes, $B_\Phi+B_W$ and~$B_R$ correspond to~$d$ and~$d_1$ in Luo and Smoller~\cite{LS09}. With the minimizing assignment of~$j$, we recover their energy identity~\cite{LS08,LS09}. Chen and Yuan~\cite{CY} obtained a nonnegative rotational remainder for a profile~$L$ of class~$C^1$ up to the endpoints. Here the primitive~$F$ in~\eqref{eq:BR} allows~$L'$ to diverge at~$M$.

\begin{proposition}\label{prop:identity}
All terms in~\eqref{eq:A}--\eqref{eq:D} are finite and nonnegative on~$\cA_{M,J}$, and~\eqref{eq:energyid} holds. In particular,
\begin{equation}\label{eq:Eupper}
|\cE(Z)-\cE(Z_0)|\le\cD(Z).
\end{equation}
\end{proposition}
\begin{proof}
Lemma~\ref{lem:sorting} shows that~$\cR$ is finite. Put~$\delta\rho=\rho-\rho_0$. Since~$\Psi_0$ is bounded, it follows from Fubini's theorem that
\begin{equation}\label{eq:Rlinear}
\int_0^\infty\frac{L(m_0(r))m_{\delta\rho}(r)}{r^3}\dd r
=\int_{\R^3}\Psi_0(r)\delta\rho\dd \boldsymbol{x}.
\end{equation}
Indeed, absolute integrability follows from
\begin{equation*}
\int_0^\infty\frac{L(m_0(r))m_{|\delta\rho|}(r)}{r^3}\dd r
=\int_{\R^3} |\delta\rho(\boldsymbol{x})|\int_{r(\boldsymbol{x})}^\infty\frac{L(m_0(s))}{s^3}\dd s\dd \boldsymbol{x}
\le\|\Psi_0\|_\infty\|\delta\rho\|_1 .
\end{equation*}
Consequently,
\begin{equation*}
B_R(\rho)=\cR(\rho)-\cR(\rho_0)-\int_{\R^3}\Psi_0\delta\rho\dd \boldsymbol{x}
\end{equation*}
is finite. It is nonnegative by convexity of~$F$. The remaining terms are finite and nonnegative by convexity of~$\Phi$, \eqref{eq:W}, and Lemma~\ref{lem:sorting}.

The Poisson equation gives~$\int_{\R^3}\nabla V_0\cdot\nabla V_{\delta\rho}\dd \boldsymbol{x}=-4\pi\int_{\R^3} V_0\delta\rho\dd \boldsymbol{x}$. Hence
\begin{equation}\label{eq:gravpolar}
-\frac1{8\pi}\big(\|\nabla V_\rho\|_2^2-\|\nabla V_0\|_2^2\big)
=\int_{\R^3} V_0\delta\rho\dd \boldsymbol{x}-\Theta(\rho).
\end{equation}
The linear terms in the internal, rotational, and gravitational energies add up to
\begin{equation*}
\int_{\R^3}(\Phi'(\rho_0)+\Psi_0+V_0)\delta\rho\dd \boldsymbol{x}
=\lambda_0\int_{\R^3}\delta\rho\dd \boldsymbol{x}+\int_{\R^3} W_0(\rho-\rho_0)\dd \boldsymbol{x}=B_W(\rho),
\end{equation*}
since the masses agree and~$W_0\rho_0=0$. Combining this with~\eqref{eq:decompE} proves~\eqref{eq:energyid} and~\eqref{eq:Eupper}.
\end{proof}

\subsection{The constrained second variation}
The form domain in~\eqref{eq:T} is a Hilbert space with the norm defined below. Set
\begin{equation*}
\cX_0=\left\{f\in\cX:\int_\Omega f\dd \boldsymbol{x}=0\right\},\qquad
\|f\|_{\cT_L}^2=\|f\|_\cX^2+
\int_{I_0}\frac{L'(m_0(r))m_f(r)^2}{r^3}\dd r.
\end{equation*}
The assumptions on~$\Phi$ and the boundedness of~$\rho_0$ give~$w\ge c>0$ on~$\Omega$. Thus the mass is a continuous linear functional on~$\cX$, since
\begin{equation*}
\|f\|_1\le\left(\int_\Omega w^{-1}\dd \boldsymbol{x}\right)^{1/2}\|f\|_\cX.
\end{equation*}
If~$(f_n)$ is Cauchy in~$\cT_L$, then~$f_n\to f$ in~$\cX_0$ and~$m_{f_n}$ converges in~$L^2(I_0,L'(m_0)r^{-3}\dd r)$. Since~$\sup_r|m_{f_n}(r)-m_f(r)|\le\|f_n-f\|_1\to0$, a subsequence converging almost everywhere identifies the weighted limit as~$m_f$. This proves completeness.

Smooth axisymmetric functions with zero integral and compact support in~$\Omega$ belong to~$\cT_L$ and are dense in~$\cX_0$ in the~$\cX$ norm. Given~$f\in\cX_0$, truncate it to compact subsets of~$\Omega$, mollify, and average over rotations about the~$z$-axis. The local upper and lower bounds on~$w$ give smooth interior approximations~$g_n\to f$ in~$\cX$. To correct the mass, fix an axisymmetric test function~$\psi$ of integral one supported in the interior. Then
\begin{equation*}
\left\|g_n-\left(\int_\Omega g_n\dd \boldsymbol{x}\right)\psi-f\right\|_\cX
\le\|g_n-f\|_\cX+\|g_n-f\|_1\|\psi\|_\cX\longrightarrow0 .
\end{equation*}
The gravitational bilinear form is bounded on~$\cX$ by~\eqref{eq:fieldestimate} and the boundedness of~$\Omega$. Hence~\eqref{eq:Q} is a well-defined continuous quadratic form on~$\cT_L$. Under additional geometric assumptions, Proposition~\ref{prop:formdomain} bounds the rotational term on all of~$\cX_0$.

For a smooth axisymmetric function~$f$ with zero integral and compact support in~$\Omega$, the curve
\begin{equation*}
\rho_s=\rho_0+sf,\qquad
u_{\theta,s}=\frac{J(m_{\rho_s})}{r},\qquad u_{r,s}=u_{z,s}=0
\end{equation*}
belongs to~$\cA_{M,J}$ for sufficiently small~$|s|$, by~\eqref{eq:masschange}. Differentiation gives
\begin{align}
\frac{\dd^2}{\dd s^2}\bigg|_{s=0}\int_{\R^3}\Phi(\rho_s)\dd \boldsymbol{x}&=\int_\Omega wf^2\dd \boldsymbol{x},\label{eq:hessian1}\\
\frac{\dd^2}{\dd s^2}\bigg|_{s=0}\cR(\rho_s)&=
\int_{I_0}\frac{L'(m_0)m_f^2}{r^3}\dd r,\label{eq:hessian2}\\
\frac{\dd^2}{\dd s^2}\bigg|_{s=0}
\left(-\frac1{8\pi}\|\nabla V_{\rho_s}\|_2^2\right)
&=-\frac1{4\pi}\|\nabla V_f\|_2^2.\label{eq:hessian3}
\end{align}
For the convexity of the rotational energy, see Luo and Smoller~\cite{LS08,LS09}. To justify~\eqref{eq:hessian2} under~\eqref{eq:L}, note that the compact support of~$f$ in~$\Omega$ and~$\int_\Omega f\dd \boldsymbol{x}=0$ imply that~$m_f$ vanishes in a neighborhood of~$[R_c,\infty)$. Moreover, $|f|\le C\rho_0$, so for sufficiently small~$|s|$ we have~$\rho_0/2\le\rho_s\le 3\rho_0/2$. Applying these bounds both inside and outside each cylinder controls the mass coordinate at both endpoints. Near the axis, $|m_f(r)|+m_{\rho_s}(r)\le Cr^2$ uniformly for small~$|s|$, so
\begin{equation*}
\frac{L'(m_{\rho_s}(r))m_f(r)^2}{r^3}\le Cr^3
\end{equation*}
where the derivative is evaluated at a positive mass. The integrand is zero if~$m_{\rho_s}=0$. On the remaining compact interval where the perturbation can contribute, the scalar derivatives are uniformly bounded. Thus we can differentiate under the integral without evaluating~$L'$ at the total mass. Summing~\eqref{eq:hessian1}--\eqref{eq:hessian3} gives~$\cQ(f)$ along this curve. For general finite-energy perturbations, we use lower bounds on the convex remainders.

Finally, differentiating~\eqref{eq:W} in~$z$ yields
\begin{equation}\label{eq:wh}
w\partial_z\rho_0=-\partial_zV_0\qquad\hbox{in }\Omega.
\end{equation}
Compact support and integration in~$z$ give
\begin{equation*}
m_h(r)=2\pi\int_0^r s\int_\R\partial_z\rho_0(s,z)\dd z\dd s=0,
\qquad \int_\Omega h\dd \boldsymbol{x}=0.
\end{equation*}
By~\eqref{eq:wh}, the boundedness of~$\nabla V_0$ and the fact that~$h\in L^1$ imply~$h\in\cX$. Thus~$h\in\cT_L$. Since distributional differentiation commutes with the Newtonian convolution, $V_h=\partial_zV_0$ and
\begin{equation*}
\int_\Omega wh^2\dd \boldsymbol{x}=-\int_\Omega h\partial_zV_0\dd \boldsymbol{x}
=-\int_\Omega hV_h\dd \boldsymbol{x}=\frac1{4\pi}\|\nabla V_h\|_2^2,
\qquad \cQ(h)=0.
\end{equation*}
Since a nonzero compactly supported density must depend on~$z$, we have~$h\ne0$.

\section{Local minimality}\label{sec:local}
For nonrotating stars, Lin, Wang, and Zhu~\cite{LWZ} chose a translation by imposing orthogonality on the field generated by the interior density. We choose a vertical translation that minimizes the~$L^2$ norm of the difference between the full gravitational fields. A sequence violating the local energy bound would then yield a nonzero element of the constrained kernel orthogonal to the translation mode.

\subsection{Translation and the phase condition}
Let
\begin{equation*}
\theta_0=\frac1{8\pi}\|\nabla V_0\|_2^2>0.
\end{equation*}
Since~$\boldsymbol{u}_0$ is independent of~$z$, vertical translations of the equilibrium change only its density. These translations preserve the energy and all the constraints defining the admissible set.

\begin{lemma}\label{lem:phase}
If~$Z\in\cA_{M,J}$ and~$d(Z,\cO)<\theta_0/2$, then the infimum in~\eqref{eq:orbital} is attained. After translating~$Z$ so that the minimum occurs at zero, we have
\begin{equation}\label{eq:phase}
\cD(Z)=d(Z,\cO),\qquad
\int_{\R^3}(\rho-\rho_0)\partial_zV_0\dd \boldsymbol{x}=0.
\end{equation}
Moreover, $d(Z,\cO)=0$ if and only if~$Z\in\cO$.
\end{lemma}
\begin{proof}
By Proposition~\ref{prop:identity}, for any~$a\in\R$, we have
\begin{equation}\label{eq:phaseidentity}
\cD_a(Z)=\cE(Z)-\cE(Z_0)+2\Theta_a(\rho).
\end{equation}
Thus minimizing~$\cD_a$ is equivalent to minimizing~$\Theta_a$. The function~$a\mapsto\Theta_a$ is continuous. Translates of a fixed~$L^2$ function converge weakly to zero as~$|a|\to\infty$, and hence
\begin{equation*}
\lim_{|a|\to\infty}\Theta_a(\rho)
=\frac1{8\pi}\|\nabla V_\rho\|_2^2+\theta_0\ge\theta_0.
\end{equation*}
By the definition of the infimum, some~$a$ satisfies~$\Theta_a\le\cD_a<\theta_0/2$. The minimum is therefore attained at a finite value of the translation parameter.

By polarization,
\begin{equation*}
\Theta_a(\rho)=\frac1{8\pi}
\big(\|\nabla V_\rho\|_2^2+\|\nabla V_0\|_2^2\big)
+\int_{\R^3}\rho\,\tau_aV_0\dd \boldsymbol{x}.
\end{equation*}
Differentiation under the integral is justified by~$\partial_zV_0\in L^\infty$. At a minimizing value of~$a$, we have $\int_{\R^3}\rho\partial_z(\tau_aV_0)\dd \boldsymbol{x}=0$. The identity
\begin{equation*}
\int_{\R^3}\rho_0\partial_zV_0\dd \boldsymbol{x}
=\iint_{\R^3\times\R^3}\rho_0(\boldsymbol{x})\rho_0(\boldsymbol{y})\frac{x_3-y_3}{|\boldsymbol{x}-\boldsymbol{y}|^3}\dd \boldsymbol{x}\dd \boldsymbol{y}=0
\end{equation*}
follows by exchanging~$\boldsymbol{x}$ and~$\boldsymbol{y}$, since~$|\boldsymbol{x}-\boldsymbol{y}|^{-2}$ is locally integrable. Applying~$\tau_{-a}$ to~$Z$ now gives~\eqref{eq:phase}.

If~$d=0$, translate the state so that the minimum occurs at zero. The equality~$B_\Phi=0$ and strict convexity give~$\rho=\rho_0$. The identities~$\cK=\cS=0$ imply~$u_r=u_z=0$ and, by Lemma~\ref{lem:sorting}, $j=j_0$. The converse follows directly from the definitions.
\end{proof}

\subsection{Compactness of normalized perturbations}
For the Vlasov--Poisson King model, Guo and Rein~\cite{GR} normalized a sequence violating coercivity by the norm of the field perturbation. We divide the density perturbation by the square root of~$A$, the sum of the nonnegative terms in the energy difference. This choice controls high densities and mass outside the star separately. Along a subsequence, the truncated interior part of the normalized density perturbation converges weakly. Its limit determines the strong limit of the normalized field perturbations.

\begin{lemma}\label{lem:compactness}
Let~$Z_n=(\rho_n,\boldsymbol{u}_n)\in\cA_{M,J}$ satisfy the phase condition in~\eqref{eq:phase}, and assume
\begin{equation}\label{eq:normalizing}
\cD(Z_n)\to0,\qquad t_n^2=A(Z_n)>0.
\end{equation}
Then there exist a subsequence, still denoted by~$Z_n$, and a function~$f\in\cT_L$ such that
\begin{align}
\int_\Omega wfh\dd \boldsymbol{x}&=0,\label{eq:limitphase}\\
\frac{\nabla V_{\rho_n}-\nabla V_0}{t_n}&\longrightarrow\nabla V_f
\quad\hbox{strongly in }L^2(\R^3),\label{eq:compactfield}\\
1&\ge\frac12\int_\Omega wf^2\dd \boldsymbol{x}+
\frac12\int_{I_0}\frac{L'(m_0)m_f^2}{r^3}\dd r.\label{eq:lowerlimit}
\end{align}
\end{lemma}
\begin{proof}
All constants below are independent of~$n$. We abbreviate~$t=t_n$. Since~$A\le\cD$, we have~$t_n\to0$.

\emph{Step 1. High densities.}
Fix~$N>2\|\rho_0\|_\infty+1$ sufficiently large. The high-density asymptotics and boundedness of~$\Phi'(\rho_0)$ imply
\begin{equation}\label{eq:highrelative}
\Phi(s)-\Phi(b)-\Phi'(b)(s-b)\ge c_Ns^{\gamma_\infty}
\quad(s>N,\ 0\le b\le\|\rho_0\|_\infty).
\end{equation}
Let
\begin{equation*}
q_n=(\rho_n-\rho_0)\ind_{\{\rho_n>N\}}\ge0.
\end{equation*}
Since~$B_\Phi\le t^2$, we have
\begin{equation}\label{eq:highbounds}
\|q_n\|_1\le Ct^2,\qquad
\int_{\R^3} q_n^{\gamma_\infty}\dd \boldsymbol{x}\le Ct^2.
\end{equation}
For~$q\ge0$ and~$\gamma>6/5$, the identity~$5/6=\sigma+(1-\sigma)/\gamma$ gives~$\sigma=(5\gamma-6)/(6(\gamma-1))$. Squaring~$\|q\|_{6/5}\le\|q\|_1^\sigma\|q\|_\gamma^{1-\sigma}$ yields
\begin{equation}\label{eq:interpolation}
\|q\|_{6/5}^2\le
\|q\|_1^{\frac{5\gamma-6}{3(\gamma-1)}}
\left(\int_{\R^3} q^\gamma\dd \boldsymbol{x}\right)^{\frac1{3(\gamma-1)}}.
\end{equation}
Lin, Wang, and Zhu~\cite{LWZ} used this interpolation estimate for the density far from a nonrotating star. We apply it to the high-density part throughout space. The two exponents on the right sum to~$5/3$. Therefore
\begin{equation}\label{eq:highsmall}
\|q_n\|_1=o(t_n),\qquad
\|q_n\|_{6/5}^2\le Ct_n^{10/3}=o(t_n^2).
\end{equation}
Thus the high-density contribution to the normalized field tends to zero for every~$\gamma_\infty>6/5$, including exponents at or below~$4/3$.

\emph{Step 2. Low densities outside the star.}
For the corresponding exterior estimates in the nonrotating case, see Lin, Wang, and Zhu~\cite{LWZ}. Set
\begin{equation*}
e_n=\rho_n\ind_{\Omega^c\cap\{\rho_n\le N\}}.
\end{equation*}
On~$\Omega^c$, the relative internal energy density is~$\Phi(\rho_n)$. Since~$\Phi(s)\ge c_Ns^{\gamma_0}$ for~$0\le s\le N$,
\begin{equation*}
\int_{\R^3} e_n^{\gamma_0}\dd \boldsymbol{x}\le Ct_n^2.
\end{equation*}
Increase the radius in~\eqref{eq:exteriorgap} so that~$\Omega\subset B_{R_0}$. Split~$e_n=e_n^{\rm near}+e_n^{\rm far}$ using~$B_{R_0}$ and its complement. On the bounded region, for~$b=1,6/5$,
\begin{equation*}
\|e_n^{\rm near}\|_b
\le |B_{R_0}|^{1/b-1/\gamma_0}\|e_n\|_{\gamma_0}
\le Ct_n^{2/\gamma_0}.
\end{equation*}
In particular,
\begin{equation}\label{eq:nearbound}
\|e_n^{\rm near}\|_1\le Ct_n^{2/\gamma_0}=o(t_n),\qquad
\|e_n^{\rm near}\|_{6/5}^2\le Ct_n^{4/\gamma_0}=o(t_n^2).
\end{equation}
Here we have used~$\gamma_0>6/5$ in H\"older's inequality and~$\gamma_0<2$ in the last equality of each estimate. On the complement, \eqref{eq:exteriorgap} and~$B_W\le t_n^2$ imply~$\|e_n^{\rm far}\|_1\le Ct_n^2$. Applying~\eqref{eq:interpolation} with~$\gamma=\gamma_0$ yields
\begin{equation}\label{eq:farbound}
\|e_n^{\rm far}\|_1=o(t_n),\qquad
\|e_n^{\rm far}\|_{6/5}^2\le Ct_n^{10/3}=o(t_n^2).
\end{equation}
Together with Step~1, these estimates show that the exterior density is negligible after normalization.

\emph{Step 3. The interior weak limit.}
Let
\begin{equation*}
p_n=(\rho_n-\rho_0)\ind_{\Omega\cap\{\rho_n\le N\}},\qquad f_n=p_n/t_n.
\end{equation*}
The function~$\Phi''$ has a positive lower bound on~$(0,N]$, because it is positive and continuous away from zero and is comparable to~$s^{\gamma_0-2}$ near zero. Consequently,
\begin{equation}\label{eq:quadraticlower}
\Phi(s)-\Phi(b)-\Phi'(b)(s-b)\ge c_N(s-b)^2
\quad(0\le s,b\le N).
\end{equation}
Thus~$c_N\|f_n\|_2^2\le B_\Phi(\rho_n)/t_n^2\le1$. Along a subsequence, $f_n\rightharpoonup f$ in~$L^2(\Omega)$. Combining the estimates for the three parts gives
\begin{equation}\label{eq:split}
\rho_n-\rho_0=t_nf_n+q_n+e_n,
\quad
\|q_n+e_n\|_1=o(t_n),\quad
\|q_n+e_n\|_{6/5}=o(t_n).
\end{equation}
Test~\eqref{eq:split} against~$\psi=1$ and~$\psi=\partial_zV_0$. The mass and phase constraints give
\begin{equation*}
\int_\Omega f_n\psi\dd \boldsymbol{x}
=-t_n^{-1}\int_{\R^3}(q_n+e_n)\psi\dd \boldsymbol{x}=o(1),
\end{equation*}
since both tests are bounded. By weak convergence in~$L^2(\Omega)$, we have~$\int_\Omega f\dd \boldsymbol{x}=0$ and
\begin{equation}\label{eq:weakphase}
\int_\Omega f\partial_zV_0\dd \boldsymbol{x}=0.
\end{equation}
The same decomposition shows that~$\rho_n\to\rho_0$ in~$L^1$, and hence in measure.

\emph{Step 4. The internal-energy lower bound.}
For~$k\ge1$, let~$E_k=\{\boldsymbol{x}\in\Omega:\rho_0(\boldsymbol{x})\ge1/k\}$. On~$E_k$, the weight~$w$ is bounded. Fix~$\eta>0$ sufficiently small. On~$E_k\cap\{|\rho_n-\rho_0|\le\eta\}$, Taylor's formula gives the uniform bound
\begin{align*}
&\Phi(\rho_n)-\Phi(\rho_0)-\Phi'(\rho_0)(\rho_n-\rho_0)\\
&\hspace{2cm}\ge\frac12\big(w-\omega_k(\eta)\big)(\rho_n-\rho_0)^2,
\end{align*}
where~$\omega_k(\eta)\to0$ as~$\eta\downarrow0$. Choose~$\eta$ so that the coefficient is positive and~$\rho_n\le N$ on this set.

Since~$\rho_n\to\rho_0$ in measure, the measure of~$\{|\rho_n-\rho_0|>\eta\}$ tends to zero. Removing this set leaves the weak limit of~$f_n$ unchanged. Indeed, for every~$v\in L^2(\Omega)$,
\begin{equation*}
\left|\int_{\Omega\cap\{|\rho_n-\rho_0|>\eta\}}f_nv\dd \boldsymbol{x}\right|
\le C\|v\ind_{\{|\rho_n-\rho_0|>\eta\}}\|_2\longrightarrow0.
\end{equation*}
Writing~$D_{n,\eta}=\{|\rho_n-\rho_0|\le\eta\}$, we thus have~$f_n\ind_{D_{n,\eta}}\rightharpoonup f$ in~$L^2(\Omega)$. Weak lower semicontinuity gives
\begin{align*}
\liminf_n t_n^{-2} B_\Phi(\rho_n)
&\ge \frac12\liminf_n\int_{E_k}(w-\omega_k(\eta))|f_n\ind_{D_{n,\eta}}|^2\dd \boldsymbol{x}\\
&\ge\frac12\int_{E_k}(w-\omega_k(\eta))f^2\dd \boldsymbol{x} .
\end{align*}
Letting~$\eta\downarrow0$ for fixed~$k$ and then applying monotone convergence as~$E_k\uparrow\Omega$, we obtain
\begin{equation}\label{eq:Philiminf}
\liminf_{n\to\infty}\frac{B_\Phi(\rho_n)}{t_n^2}
\ge\frac12\int_\Omega wf^2\dd \boldsymbol{x}.
\end{equation}
In particular, $f\in\cX$. Combining~\eqref{eq:weakphase} with~\eqref{eq:wh} proves~\eqref{eq:limitphase}.

\emph{Step 5. The rotational lower bound.}
For each~$r>0$, the indicator of~$\Omega\cap\{r(\boldsymbol{x})<r\}$ is an~$L^2(\Omega)$ test function. Thus~\eqref{eq:split} implies
\begin{equation}\label{eq:masslimit}
\frac{m_{\rho_n}(r)-m_0(r)}{t_n}\longrightarrow m_f(r).
\end{equation}
For~$r\in I_0$, the function~$F$ is~$C^2$ near~$m_0(r)$, so Taylor's formula gives
\begin{equation*}
\frac{F(m_{\rho_n})-F(m_0)-L(m_0)(m_{\rho_n}-m_0)}{t_n^2}
\longrightarrow\frac12L'(m_0)m_f^2.
\end{equation*}
Since the convex remainder is nonnegative, its integral over~$I_0$ gives a lower bound for the full integral. This argument requires no value of~$L'$ at~$m_0=M$. Fatou's lemma on~$I_0$ yields
\begin{equation}\label{eq:Rliminf}
\liminf_{n\to\infty}\frac{B_R(\rho_n)}{t_n^2}
\ge\frac12\int_{I_0}\frac{L'(m_0)m_f^2}{r^3}\dd r.
\end{equation}
Since~$A(Z_n)/t_n^2=1$ and each term in~$A$ is nonnegative, the bounds~\eqref{eq:Philiminf} and~\eqref{eq:Rliminf} give~\eqref{eq:lowerlimit} and show that~$f\in\cT_L$.

\emph{Step 6. Compactness of the field.}
On the bounded set~$\Omega$, the kernel~$|\boldsymbol{x}-\boldsymbol{y}|^{-1}$ belongs to~$L^2(\Omega\times\Omega)$. Indeed, the singularity~$|\boldsymbol{x}-\boldsymbol{y}|^{-2}$ is locally integrable in three dimensions. Hence
\begin{equation*}
Tf(\boldsymbol{x})=\int_\Omega\frac{f(\boldsymbol{y})}{|\boldsymbol{x}-\boldsymbol{y}|}\dd \boldsymbol{y}
\end{equation*}
is a compact operator on~$L^2(\Omega)$. As~$f_n\rightharpoonup f$,
\begin{equation*}
\frac1{4\pi}\|\nabla V_{f_n-f}\|_2^2
=\int_\Omega(f_n-f)T(f_n-f)\dd \boldsymbol{x}\longrightarrow0.
\end{equation*}
Finally, by~\eqref{eq:fieldestimate} and~\eqref{eq:split}, we have
\begin{equation*}
\left\|\frac{\nabla V_{\rho_n}-\nabla V_0}{t_n}-\nabla V_f\right\|_2
\le \|\nabla V_{f_n-f}\|_2+\frac C{t_n}\|q_n+e_n\|_{6/5}\longrightarrow0 .
\end{equation*}
\end{proof}

\begin{remark}\label{rem:compactness}
Lemma~\ref{lem:compactness} concerns sequences approaching the steady state with the normalization~$t_n^2=A(Z_n)$. A uniform bound on~$B_W$ controls the mass in the far field but still allows a fixed amount of mass to escape to infinity. A uniform bound on the internal energy likewise allows oscillations in the density.
\end{remark}

\subsection{Proof of the local variational principle}
\begin{proof}[Proof of Theorem~\ref{thm:local}]
We first prove that there exist~$r,c>0$ such that if~$Z\in\cA_{M,J}$ satisfies the phase condition and~$\cD(Z)\le r$, then we have
\begin{equation}\label{eq:Acoercive}
\cE(Z)-\cE(Z_0)\ge cA(Z).
\end{equation}
If this were false, there would be states~$Z_n\in\cA_{M,J}$ satisfying the phase condition such that
\begin{equation*}
\cD(Z_n)\to0,\qquad A(Z_n)>0,\qquad
\frac{\cE(Z_n)-\cE(Z_0)}{A(Z_n)}<\frac1n.
\end{equation*}
Indeed, if~$A=0$, strict convexity and Lemma~\ref{lem:sorting} give~$Z=Z_0$, so~\eqref{eq:Acoercive} holds with equality. Set~$t_n^2=A(Z_n)$ and apply Lemma~\ref{lem:compactness}. By~\eqref{eq:energyid} and~\eqref{eq:compactfield},
\begin{equation}\label{eq:thetaf}
\frac{\Theta(\rho_n)}{t_n^2}\longrightarrow
\theta(f):=\frac1{8\pi}\|\nabla V_f\|_2^2\ge1.
\end{equation}
By~\eqref{eq:lowerlimit}, we have
\begin{equation*}
\frac12\cQ(f)
=\frac12\int_\Omega wf^2\dd \boldsymbol{x}+
\frac12\int_{I_0}\frac{L'(m_0)m_f^2}{r^3}\dd r-\theta(f)
\le1-\theta(f)\le0.
\end{equation*}
By~\eqref{eq:ND}, we have~$\cQ(f)\ge0$. Thus~$\cQ(f)=0$, and hence~$f=bh$. The phase condition~\eqref{eq:limitphase} implies~$b\|h\|_\cX^2=0$, hence~$f=0$. This contradicts~\eqref{eq:thetaf}. Thus~\eqref{eq:Acoercive} holds.

Reduce~$c$, if necessary, so that~$c\le1/2$. For states satisfying the phase condition and~$\cD(Z)\le r$, combining~\eqref{eq:energyid} with~\eqref{eq:Acoercive} gives
\begin{equation*}
\Theta\le(1-c)A,\qquad \cD=A+\Theta\le(2-c)A\le2A.
\end{equation*}
Hence~$\cE(Z)-\cE(Z_0)\ge(c/2)\cD(Z)$. Take~$r_*<\min\{r,\theta_0/2\}$. If~$d(Z,\cO)\le r_*$, then Lemma~\ref{lem:phase} gives a translate of the state satisfying the phase condition with~$\cD=d$. Applying the estimate to this translate proves the lower bound in~\eqref{eq:coercivity}. The upper bound follows from~\eqref{eq:phaseidentity}.
\end{proof}

\begin{corollary}\label{cor:restricted}
Let
\begin{equation*}
\cB_{r_*}=\{Z\in\cA_{M,J}:d(Z,\cO)\le r_*\}.
\end{equation*}
Under the assumptions of Theorem~\ref{thm:local}, we have
\begin{equation}\label{eq:ballminimum}
\min_{\cB_{r_*}}\cE=\cE(Z_0),\qquad
\operatorname*{argmin}_{\cB_{r_*}}\cE=\cO.
\end{equation}
For~$0<s\le r_*$, every nonempty level set~$d(Z,\cO)=s$ has an energy gap of at least~$c_*s$. Furthermore, if~$Z_n\in\cB_{r_*}$ and~$\cE(Z_n)\to\cE(Z_0)$, then~$d(Z_n,\cO)\to0$.
\end{corollary}
\begin{proof}
For~$Z\in\cB_{r_*}$, \eqref{eq:coercivity} gives~$\Delta(Z):=\cE(Z)-\cE(Z_0)\ge c_*s$ with~$s=d(Z,\cO)$. By Lemma~\ref{lem:phase} and translation invariance, \mbox{$\Delta(Z)=0$} exactly on~$\cO$. Finally, $0\le d(Z_n,\cO)\le\Delta(Z_n)/c_*\to0$ for any minimizing sequence.
\end{proof}

\section{Conditional nonlinear orbital stability}\label{sec:nonlinear}
The local energy bound controls the density, the meridional kinetic energy, and the excess rotational energy. We use the equality case in Lemma~\ref{lem:sorting} to prove convergence of the velocity in the weighted kinetic norm. To propagate the bound in time, we combine continuity of the gravitational field with the upper bound on the total energy.

\subsection{The energy topology}\label{subsec:metric}
The orbital relative energy measures deviations from the equilibrium orbit. To compare two states, we use the metric in~\eqref{eq:metric}, which measures differences in~$\rho$, $\sqrt\rho\,\boldsymbol{u}$, and the total internal energy. Vertical translations act by isometries, and the orbit of~$Z_0$ is closed. Indeed, if~$|a-b|$ exceeds the diameter of the support of the equilibrium density, then~$\|\tau_a\rho_0-\tau_b\rho_0\|_1=2M$. The translation parameters of any convergent sequence of translates are therefore bounded. A subsequence of the parameters converges, and continuity of translations places the limit state on the orbit. Thus~\eqref{eq:metricorb} gives the distance from a state to the equilibrium orbit in this metric.

\begin{proposition}\label{prop:topology}
For any sequence~$Z_n\in\cA_{M,J}$, we have
\begin{equation}\label{eq:topoequiv}
d(Z_n,\cO)\to0\quad\text{if and only if}\quad d_{E,\cO}(Z_n)\to0.
\end{equation}
This equivalence holds under the assumptions on the equilibrium and the distribution constraint, even without~\eqref{eq:ND}.
\end{proposition}
\begin{proof}
Assume first that~$d(Z_n,\cO)\to0$. For large~$n$, choose a minimizing translation for each state so that~$\cD(Z_n)\to0$. Whenever~$A(Z_n)=0$, the translated state equals~$Z_0$. For the remaining states, the unnormalized estimates in Steps~1--3 of Lemma~\ref{lem:compactness} give
\begin{equation}\label{eq:densitystrong}
\rho_n\longrightarrow\rho_0\quad\hbox{in }L^1\cap L^p.
\end{equation}
The truncated interior difference tends to zero in~$L^2(\Omega)$ and hence in~$L^p(\Omega)$ since the star has finite volume. The high-density part tends to zero in both~$L^1$ and~$L^{\gamma_\infty}$, and the exterior low-density part tends to zero in both~$L^1$ and~$L^{\gamma_0}$. Interpolation proves~\eqref{eq:densitystrong}.

Since~$\Phi'(\rho_0)$ and~$\Psi_0$ are bounded, convergence in~$L^1$ makes the linear terms in the two remainders tend to zero. Thus~$B_\Phi,B_R\to0$ imply
\begin{equation}\label{eq:internalrotconv}
\int_{\R^3}\Phi(\rho_n)\dd \boldsymbol{x}\to\int_{\R^3}\Phi(\rho_0)\dd \boldsymbol{x},
\qquad \cR(\rho_n)\to\cR(\rho_0).
\end{equation}
The rotational kinetic energies then satisfy
\begin{equation}\label{eq:rotkinconv}
\frac12\int_{\R^3}\rho_n\frac{j_n^2}{r^2}\dd \boldsymbol{x}
=\cR(\rho_n)+\cS(Z_n)\longrightarrow\cR(\rho_0).
\end{equation}

It remains to prove convergence of the velocity in the weighted kinetic norm. Consider the joint measures
\begin{equation*}
\nu_n(\dd \boldsymbol{x},\dd j)=\rho_n(\boldsymbol{x})\dd \boldsymbol{x}\,\delta_{j_n(\boldsymbol{x})}(\dd j).
\end{equation*}
The spatial marginals converge in total variation by~\eqref{eq:densitystrong}. The distribution of specific angular momentum is fixed and supported on~$[0,J(M)]$. Hence the measures are tight. Applying Prokhorov's theorem~\cite{AGS} to~$\nu_n/M$ and rescaling, we obtain a narrowly convergent subsequence of~$\nu_n$. Every such limit~$\nu$ has mass~$M$ and marginals~$\rho_0\dd \boldsymbol{x}$ and~$J_\#(\dd s|_{(0,M)})$.
The function~$j^2/(2r^2)$ is nonnegative and lower semicontinuous, where we assign the value~$+\infty$ for~$r=0,j\ne0$ and zero for~$r=j=0$. By lower semicontinuity under narrow convergence~\cite{AGS} and~\eqref{eq:rotkinconv}, the integral of this function against~$\nu$ is at most~$\cR(\rho_0)$. Lemma~\ref{lem:sorting} gives the reverse inequality and identifies the equality case. Hence
\begin{equation}\label{eq:jointlimit}
\nu=\rho_0(\boldsymbol{x})\dd \boldsymbol{x}\,\delta_{j_0(r(\boldsymbol{x}))}(\dd j).
\end{equation}
Every convergent subsequence has this limit, so the entire sequence converges narrowly.

By~\eqref{eq:steadydata} and~\eqref{eq:boundedfields}, the function~$j_0/r^2$ is continuous and bounded for~$r>0$. Choose a continuous cutoff~$\chi_\delta$ equal to zero for~$r\le\delta$ and one for~$r\ge 2\delta$, with values in~$[0,1]$. Extended by zero on the axis, $\chi_\delta(r)j j_0/r^2$ is bounded and continuous on~$\R^3\times[0,J(M)]$. With~$C=J(M)\|j_0/r^2\|_\infty$,
\begin{equation*}
\left|\int_{\R^3\times[0,J(M)]}(1-\chi_\delta)\frac{j j_0}{r^2}\dd\nu_n\right|
\le C\left(\|\rho_n-\rho_0\|_1+\int_{\{r<2\delta\}}\rho_0\dd \boldsymbol{x}\right).
\end{equation*}
By~\eqref{eq:jointlimit}, we can pass to the limit in the integral with the cutoff. Letting~$\delta\downarrow0$ in the preceding estimate, we obtain
\begin{equation*}
\int_{\R^3}\rho_n\frac{j_nj_0}{r^2}\dd \boldsymbol{x}\longrightarrow
\int_{\R^3}\rho_0\frac{j_0^2}{r^2}\dd \boldsymbol{x}.
\end{equation*}
The integrals of the bounded function~$j_0^2/r^2$ against~$\rho_n$ also converge by the strong convergence of the densities. Expanding the square and using~\eqref{eq:rotkinconv}, we obtain
\begin{equation*}
\int_{\R^3}\rho_n\left|\frac{j_n-j_0}{r}\right|^2\dd \boldsymbol{x}\longrightarrow0.
\end{equation*}
Since~$\cK(Z_n)\to0$, this implies~$\int_{\R^3}\rho_n|\boldsymbol{u}_n-\boldsymbol{u}_0|^2\dd \boldsymbol{x}\to0$. Finally,
\begin{align*}
\|\sqrt{\rho_n}\boldsymbol{u}_n-\sqrt{\rho_0}\boldsymbol{u}_0\|_2
&\le\|\sqrt{\rho_n}(\boldsymbol{u}_n-\boldsymbol{u}_0)\|_2
+\|\boldsymbol{u}_0\|_\infty\|\sqrt{\rho_n}-\sqrt{\rho_0}\|_2\\
&\le\|\sqrt{\rho_n}(\boldsymbol{u}_n-\boldsymbol{u}_0)\|_2
+\|\boldsymbol{u}_0\|_\infty\|\rho_n-\rho_0\|_1^{1/2}\longrightarrow0.
\end{align*}
Together with~\eqref{eq:densitystrong} and~\eqref{eq:internalrotconv}, this proves the forward implication in~\eqref{eq:topoequiv}.

Conversely, suppose~$d_{E,\cO}(Z_n)\to0$. After translating each state to approximate the infimum, we have~$d_E(Z_n,Z_0)\to0$. Interpolating between the two density norms gives convergence in~$L^{6/5}$, and~\eqref{eq:fieldestimate} gives~$\Theta(\rho_n)\to0$. The other terms of~$d_E$ imply~$\cE(Z_n)\to\cE(Z_0)$. The identity~\eqref{eq:energyid} then gives~$\cD(Z_n)\to0$, proving the reverse implication.
\end{proof}

\subsection{Admissible finite-energy weak solutions}
We write the gravitational force in~\eqref{eq:EP} in divergence form. For the corresponding stress tensor with the opposite sign convention for the Poisson equation, see Alves~\cite{Alves}. The divergence form uses only finite field energy and requires no additional integrability of~$\rho\nabla V$. Set
\begin{equation}\label{eq:stress}
\boldsymbol{T}_V=\frac1{4\pi}\left(\nabla V\otimes\nabla V-\frac12|\nabla V|^2\boldsymbol{I}\right).
\end{equation}
For smooth fields, $\nabla\cdot \boldsymbol{T}_V=\rho\nabla V$. For a finite-energy state, $\boldsymbol{T}_V\in L^1$, so its divergence is defined as a distribution.

\begin{definition}\label{def:solution}
Let~$Z^{\rm in}=(\rho^{\rm in},\boldsymbol{u}^{\rm in})\in\cA_{M,J}$, $\boldsymbol{q}^{\rm in}=\rho^{\rm in}\boldsymbol{u}^{\rm in}$, and~$0<T\le\infty$. An admissible solution on~$[0,T)$ is a measurable axisymmetric pair~$(\rho,\boldsymbol{q})$ with a representative~$Z(t)=(\rho(t),\boldsymbol{u}(t))$ specified for every~$t\in[0,T)$. We require the following conditions.
\begin{enumerate}[label=\textup{(\roman*)},leftmargin=2.8em]
\item~$\rho\ge0$, $\boldsymbol{q}=\rho \boldsymbol{u}$, and~$\boldsymbol{q}=0$ on~$\{\rho=0\}$. With~$V=V_\rho$, for each~$T'<T$,
\begin{equation}\label{eq:timebound}
\sup_{0\le t\le T'}\left(
\int_{\R^3}\rho(t)\dd \boldsymbol{x}+\int_{\R^3}\Phi(\rho(t))\dd \boldsymbol{x}+
\int_{\R^3}\frac{|\boldsymbol{q}(t)|^2}{\rho(t)}\dd \boldsymbol{x}+\|\nabla V(t)\|_2^2\right)<\infty.
\end{equation}
The kinetic quotient is zero where~$\rho=\boldsymbol{q}=0$.
\item The continuity and momentum equations hold in the sense that
\begin{align}
&\int_0^T\!\int_{\R^3}(\rho\partial_t\varphi+\boldsymbol{q}\cdot\nabla\varphi)\dd \boldsymbol{x}\dd t
+\int_{\R^3}\rho^{\rm in}\varphi(0)\dd \boldsymbol{x}=0,\label{eq:weakcontinuity}\\
&\int_0^T\!\int_{\R^3}\left[\boldsymbol{q}\cdot\partial_t\boldsymbol{\psi}+
\left(\frac{\boldsymbol{q}\otimes \boldsymbol{q}}{\rho}+P(\rho)\boldsymbol{I}+\boldsymbol{T}_V\right):\nabla\boldsymbol{\psi}\right]\dd \boldsymbol{x}\dd t
+\int_{\R^3} \boldsymbol{q}^{\rm in}\cdot\boldsymbol{\psi}(0)\dd \boldsymbol{x}=0\label{eq:weakmomentum}
\end{align}
for all~$\varphi\in C_c^1([0,T)\times\R^3)$ and~$\boldsymbol{\psi}\in C_c^1([0,T)\times\R^3;\R^3)$. The potential is the Newtonian potential, so~$\Delta V=4\pi\rho$ in distributions. For a general finite-energy density, this normalization specifies the condition at infinity without imposing a pointwise trace.
\item~$Z(0)=Z^{\rm in}$ and~$Z(t)\in\cA_{M,J}$ for every~$t\in[0,T)$. Thus the mass and the distribution of specific angular momentum in~\eqref{eq:Casimir} are conserved at every time.
\item The density representative and the total energy satisfy~\eqref{eq:timeassumptions}.
\end{enumerate}
A global admissible solution is one defined on~$[0,\infty)$.
\end{definition}
All fluxes in this definition are locally integrable. In fact, $P(s)/\Phi(s)$ is continuous on~$(0,\infty)$ and has limits~$\gamma_0-1$ and~$\gamma_\infty-1$ at zero and infinity, respectively, by~\eqref{eq:asymptotic}. Thus~$P(s)\le C\Phi(s)$. To check the sign of the gravitational flux, we compute for smooth~$V$
\begin{equation*}
4\pi(\nabla\cdot \boldsymbol{T}_V)_i
=(\partial_i V)\Delta V+
\sum_{k=1}^3\partial_{ik}V\,\partial_kV-\tfrac12\partial_i|\nabla V|^2
=4\pi\rho\,\partial_i V ,
\end{equation*}
so the term involving~$\boldsymbol{T}_V$ in~\eqref{eq:weakmomentum} represents the gravitational force in~\eqref{eq:EP} with the correct sign.

For the distribution constraint in~(iii), it suffices that~\eqref{eq:renormalized} hold for bounded~$C^1$ functions~$b$ and that each integral~$\int_{\R^3}\rho b(j)\dd \boldsymbol{x}$ be continuous in time with its prescribed initial value. Indeed, a spatial cutoff at radius~$R$ produces a flux error bounded by
\begin{equation*}
\frac{C\|b\|_\infty}{R}\int_0^{T'}\!\int_{\R^3}|\boldsymbol{q}|\dd \boldsymbol{x}\dd t,
\end{equation*}
which tends to zero by Cauchy--Schwarz and~\eqref{eq:timebound}. This gives conservation of~$\int_{\R^3}\rho b(j)\dd \boldsymbol{x}$, and hence of the distribution. For a general distributional solution, such a renormalization property is not automatic.

The weak continuity equation determines each scalar pairing with a spatial test function up to a null set in time. Condition~(iv) selects its continuous representative. In particular, \eqref{eq:timeassumptions} holds if the total energy is continuous and nonincreasing and~$\nabla V$ is strongly continuous in~$L^2$, since
\begin{equation*}
\int_{\R^3}\rho(t)\varphi\dd \boldsymbol{x}=-\frac{1}{4\pi}\int_{\R^3}\nabla V(t)\cdot\nabla\varphi\dd \boldsymbol{x} .
\end{equation*}

\subsection{Continuity of the field and orbital stability}
For general perturbations of nonrotating stars, Lin, Wang, and Zhu~\cite{LWZ} assumed continuity in time of the distance to the reference star. For Vlasov--Poisson weak solutions, Lemou, M\'ehats, and Rapha\"el~\cite{LMR} combined continuity of the potential with an energy bound to propagate a local estimate. We estimate the change in the gravitational field by testing the continuity equation against a mollified function and bounding the error by interpolation. We then construct a continuous upper bound for the orbital relative energy even when the total energy jumps.

\begin{lemma}\label{lem:timecontinuity}
Let~$Z$ be an admissible solution and put~$\beta=5/2-3/p$, where~$p$ is given by~\eqref{eq:p}. For any~$0<T'<T$, there exists a constant~$C_{T'}$ such that
\begin{equation}\label{eq:fieldtime}
\|\nabla V(t)-\nabla V(s)\|_2
\le C_{T'}|t-s|^{\beta/(\beta+3/2)}
\qquad(0\le s,t\le T').
\end{equation}
In particular, $G(t)=\inf_{a\in\R}\Theta_a(\rho(t))$ is continuous. If the total energy is continuous, so is~$d(Z(t),\cO)$.
\end{lemma}
\begin{proof}
By~\eqref{eq:timebound} and the assumptions on the pressure, we have
\begin{align*}
\|\rho(t)\|_p^p
&\le M+C\int_{\R^3}\Phi(\rho(t))\dd \boldsymbol{x}\le C_{T'},\\
\|\boldsymbol{q}(t)\|_1&\le M^{1/2}\left(\int_{\R^3}\frac{|\boldsymbol{q}(t)|^2}{\rho(t)}\dd \boldsymbol{x}\right)^{1/2}\le C_{T'} .
\end{align*}
For~$\varphi\in C_c^\infty(\R^3)$, testing~\eqref{eq:weakcontinuity} with~$\chi(t)\varphi(\boldsymbol{x})$ gives the distributional derivative of~$\int_{\R^3}\rho(t)\varphi\dd \boldsymbol{x}$. By the continuity of this pairing in time, we have for any~$s<t$ in~$[0,T']$
\begin{equation}\label{eq:timetrace}
\int_{\R^3}(\rho(t)-\rho(s))\varphi\dd \boldsymbol{x}
=\int_s^t\!\int_{\R^3} \boldsymbol{q}(\tau)\cdot\nabla\varphi\dd \boldsymbol{x}\dd\tau .
\end{equation}
Take a test function with~$\|\nabla\varphi\|_2\le1$. Let~$\varphi_\ell=\eta_\ell*\varphi$ for a smooth compactly supported mollifier~$\eta_\ell(\boldsymbol{x})=\ell^{-3}\eta(\boldsymbol{x}/\ell)$. The fundamental theorem of calculus along segments and the Sobolev inequality yield
\begin{align*}
\|\varphi-\varphi_\ell\|_2
&\le\int_{\R^3}\eta_\ell(\boldsymbol{y})|\boldsymbol{y}|\dd \boldsymbol{y}\,\|\nabla\varphi\|_2\le C\ell,\\
\|\varphi-\varphi_\ell\|_6&\le 2C,\qquad
\|\nabla\varphi_\ell\|_\infty\le\|\eta_\ell\|_2\le C\ell^{-3/2}.
\end{align*}
Since~$1/p' = 1-1/p=\beta/2+(1-\beta)/6$ with~$0<\beta<1$, interpolation gives~$\|\varphi-\varphi_\ell\|_{p'}\le C\ell^\beta$. We split the pairing and apply~\eqref{eq:timetrace} to~$\varphi_\ell$ to obtain
\begin{align*}
\left|\int_{\R^3}(\rho(t)-\rho(s))\varphi\dd \boldsymbol{x}\right|
&\le \|\rho(t)-\rho(s)\|_p\|\varphi-\varphi_\ell\|_{p'}
 +\int_s^t\|\boldsymbol{q}(\tau)\|_1\|\nabla\varphi_\ell\|_\infty\dd\tau\\
&\le C_{T'}\big(\ell^\beta+|t-s|\ell^{-3/2}\big).
\end{align*}
Choose~$\ell=|t-s|^{1/(\beta+3/2)}$. The supremum of the absolute value of this pairing over all such test functions is~$\|\nabla V(t)-\nabla V(s)\|_2/(4\pi)$ by the Poisson equation and the density of~$C_c^\infty$ in~$\dot H^1$. This proves~\eqref{eq:fieldtime}.

The triangle inequality gives
\begin{equation*}
\sqrt{8\pi}\,\big|\sqrt{G(t)}-\sqrt{G(s)}\big|
\le\|\nabla V(t)-\nabla V(s)\|_2 .
\end{equation*}
Taking the infimum in~\eqref{eq:phaseidentity} yields
\begin{equation}\label{eq:orbitfield}
d(Z(t),\cO)=\cE(Z(t))-\cE(Z_0)+2G(t),
\end{equation}
which proves the last assertion.
\end{proof}

\begin{proof}[Proof of Theorem~\ref{thm:nonlinear}]
Write~$d_t=d(Z(t),\cO)$ and~$\Delta_t=\cE(Z(t))-\cE(Z_0)$. Suppose~$d_0<c_*r_*$. Bounding the total energy in~\eqref{eq:orbitfield} by its initial value gives a continuous upper bound~$B$ for the orbital relative energy,
\begin{equation}\label{eq:barrier}
d_t=\Delta_t+2G(t)\le B(t):=\Delta_0+2G(t),\qquad B(0)=d_0 .
\end{equation}
If~$B$ reaches~$r_*$ at~$t_*$, then~$d_{t_*}\le r_*$, so~\eqref{eq:coercivity} yields
\begin{align*}
2G(t_*)&=d_{t_*}-\Delta_{t_*}\le(1-c_*)d_{t_*}\le(1-c_*)r_*,\\
r_*&=B(t_*)\le d_0+(1-c_*)r_*<r_* .
\end{align*}
Thus~$d_t\le B(t)<r_*$ throughout~$[0,T)$. Applying~\eqref{eq:coercivity} again gives~$c_*d_t\le\Delta_t\le\Delta_0\le d_0$.

For stability in the energy metric, choose~$\eta>0$ so that~$d(Z,\cO)<\eta$ implies~$d_{E,\cO}(Z)<\eps/2$. Otherwise there are~$Z_n$ with~$d(Z_n,\cO)<1/n$ and~$d_{E,\cO}(Z_n)\ge\eps/2$, contrary to Proposition~\ref{prop:topology}. By the converse implication in Proposition~\ref{prop:topology}, we can choose~$\delta>0$ sufficiently small so that if~$d_{E,\cO}(Z(0))<\delta$, then we have
\begin{equation*}
d_0<c_*\min\{r_*,\eta\}.
\end{equation*}
By~\eqref{eq:stability} and the choice of~$\eta$, we have~$\sup_{t<T}d_{E,\cO}(Z(t))\le\eps/2$.
\end{proof}

\begin{remark}
The estimate holds for every admissible solution, even if the solution is not unique. Its constants depend on the equilibrium. The local energy bound~\eqref{eq:coercivity} may degenerate when the constrained form acquires an additional zero mode.
\end{remark}

\subsection{Proof of the one-sided stability criterion}\label{subsec:onesided}
To prove Theorem~\ref{thm:onesided}, we construct a comparison state with the prescribed distribution of~$j$. We first move the mass a short distance away from the axis. The factor~$1/(2r^2)$ is then bounded on the support of the new density, which allows us to estimate the cost of restoring the prescribed distribution.

\begin{lemma}\label{lem:recover}
Under the assumptions of Theorem~\ref{thm:local}, put~$G(\rho)=\inf_a\Theta_a(\rho)$ and fix~$0<b<r_*/2$. Let~$Z_n$ be axisymmetric states satisfying~\eqref{eq:admissible} and
\begin{equation}\label{eq:recover}
G(\rho_n)\le b,\qquad \cE(Z_n)\le\cE(Z_0)+o(1),\qquad \Delta_J(Z_n)\to0.
\end{equation}
Then~$d_{E,\cO}(Z_n)\to0$ and~$G(\rho_n)\to0$.
\end{lemma}
\begin{proof}
By the triangle inequality and the bound on~$G(\rho_n)$, we have~$\|\nabla V_{\rho_n}\|_2\le C$. The energy bound then controls the internal and kinetic energies and hence~$\|\rho_n\|_p$. Write~$J_c=J(M)$ and choose~$\ell_n\downarrow0$ such that~$\Delta_J(Z_n)/\ell_n^2\to0$. For instance, take~$\ell_n=(n^{-1}+\sup_{k\ge n}\Delta_J(Z_k))^{1/4}$. In cylindrical coordinates set
\begin{equation*}
T_\ell(r,\theta,z)=(\sqrt{r^2+\ell^2},\theta,z),\qquad
\widetilde\rho_n(T_{\ell_n}\boldsymbol{x})=\rho_n(\boldsymbol{x}),
\end{equation*}
and set~$\widetilde\rho_n=0$ for~$r\le\ell_n$. Since~$r\dd r=\tfrac12\dd(r^2)$, the map preserves volume on~$\{r>0\}$ and moves each point by at most~$\ell$. Thus the internal energy is unchanged and
\begin{equation}\label{eq:movedfield}
\|\nabla V_{\widetilde\rho_n}-\nabla V_{\rho_n}\|_2=o(1).
\end{equation}
Indeed, for~$\|\nabla\varphi\|_2\le1$, mollification at scale~$h$ as in Lemma~\ref{lem:timecontinuity} gives
\begin{equation*}
\left|\int_{\R^3}(\widetilde\rho_n-\rho_n)\varphi\dd\boldsymbol{x}\right|
\le C h^\beta+M\ell_n\|\nabla\varphi_h\|_\infty
\le C(h^\beta+\ell_n h^{-3/2}).
\end{equation*}
Take~$h=\sqrt{\ell_n}$ and use duality.

For the density~$\widetilde\rho_n$, we choose the sorted assignment~$J(m_{\widetilde\rho_n}(r))$ and set the meridional velocity equal to zero. This defines~$\widetilde Z_n\in\cA_{M,J}$ by~\eqref{eq:masschange}, since the new radius is at least~$\ell_n$. In the original coordinates write
\begin{equation*}
\dd\mu_n=\rho_n\dd\boldsymbol{x},\quad
q_n(r)=\frac1{2(r^2+\ell_n^2)},\quad
a_n=\min\{J_c,\max\{j_n,0\}\},\quad b_n=J(m_{\rho_n}(r)).
\end{equation*}
Since~$T_{\ell_n}$ preserves the order of the cylinders and the mass enclosed by each corresponding cylinder, we have~$\cR(\widetilde\rho_n)=\int_{\R^3} q_n b_n^2\dd\mu_n$.
For~$0<s<J_c$, let~$R_n(s)$ be the smallest radius such that~$m_{\rho_n}(R_n(s))=J^{-1}(s)$. Up to a~$\mu_n$-null set, $B_n(s)=\{b_n>s\}$ is the outer region~$\{r>R_n(s)\}$. Put~$A_n(s)=\{a_n>s\}$. As in~\eqref{eq:bathtub},
\begin{align*}
H_n(s)&=\int_{\R^3} (q_n(r)-q_n(R_n(s)))(\ind_{A_n(s)}-\ind_{B_n(s)})\dd\mu_n\\
&=\int_{A_n(s)\mathbin{\triangle}B_n(s)}|q_n(r)-q_n(R_n(s))|\dd\mu_n\ge0 .
\end{align*}
For~$0<s<J_c$, clipping leaves the set~$\{j_n>s\}$ unchanged. Hence
\begin{align*}
\int_{\R^3}q_n(r)(\ind_{A_n(s)}-\ind_{B_n(s)})\dd\mu_n
&=H_n(s)+q_n(R_n(s))\big[J^{-1}(s)-N_{Z_n}(s)\big].
\end{align*}
The radius~$R_n(s)$ is nondecreasing in~$s$ and hence measurable. For each fixed~$n$, $q_n$ is bounded and~$\mu_n$ has mass~$M$. We may therefore integrate against~$2s\dd s$ over~$(0,J_c)$ and interchange the integrals. Since~$2s q_n(R_n(s))\le J_c/\ell_n^2$, we obtain
\begin{equation}\label{eq:layercost}
\int_{\R^3} q_n a_n^2\dd\mu_n-\cR(\widetilde\rho_n)
\ge\int_0^{J_c}2s H_n(s)\dd s-\frac{J_c}{\ell_n^2}\Delta_J(Z_n).
\end{equation}
Only the negative part of the mass difference incurs a cost. Since~$a_n(j_n-a_n)\ge0$ and~$q_n(r)\le 1/(2r^2)$ for~$r>0$, we have
\begin{equation*}
\frac{j_n^2}{2r^2}\ge \frac{(j_n-a_n)^2}{2r^2}+q_n(r)a_n^2 .
\end{equation*}
The field norms are bounded, so~\eqref{eq:movedfield} makes the change in gravitational energy~$o(1)$. Combining this estimate with~\eqref{eq:layercost} and the energy bound in~\eqref{eq:recover}, we obtain
\begin{equation}\label{eq:compared}
\cE(\widetilde Z_n)+\cK(Z_n)+\int_{\R^3}\frac{(j_n-a_n)^2}{2r^2}\dd\mu_n
+\int_0^{J_c}2s H_n(s)\dd s\le\cE(Z_0)+o(1).
\end{equation}

By~\eqref{eq:movedfield}, $G(\widetilde\rho_n)\le b+o(1)$. Applying~\eqref{eq:phaseidentity} to the comparison state gives
\begin{equation*}
0\le d(\widetilde Z_n,\cO)
=\cE(\widetilde Z_n)-\cE(Z_0)+2G(\widetilde\rho_n)
\le 2b+o(1)<r_*
\end{equation*}
for large~$n$. By Theorem~\ref{thm:local}, we have~$d(\widetilde Z_n,\cO)\to0$ and~$\cE(\widetilde Z_n)\to\cE(Z_0)$. Hence the last three terms on the left of~\eqref{eq:compared} tend to zero. By Proposition~\ref{prop:topology}, we can choose vertical translations such that~$\widetilde\rho_n\to\rho_0$ in~$L^1\cap L^p$. The internal energies also converge. The translations commute with~$T_{\ell_n}$. For~$q=1,p$, the change of variables gives
\begin{equation*}
\|\rho_n-\rho_0\|_q\le\|\widetilde\rho_n-\rho_0\|_q
+\|\rho_0\circ T_{\ell_n}-\rho_0\|_q\longrightarrow0,
\end{equation*}
where the last term tends to zero by continuity and compact support of~$\rho_0$. In particular, $G(\rho_n)\to0$ by interpolation and~\eqref{eq:fieldestimate}.

We next prove convergence of the original velocities. By~\eqref{eq:compared} and the convergence of~$\cE(\widetilde Z_n)$, every subsequence has a further subsequence along which~$H_n(s)\to0$ for almost every~$s\in(0,J_c)$. Fix such an~$s$. Choose~$R$ such that~$\supp\rho_0\subset\{r\le R\}$. Since~$J^{-1}(s)<M$ and~$m_{\rho_n}(R)\to M$ by the~$L^1$ convergence of the densities, we have~$R_n(s)\le R$ for all sufficiently large~$n$. For~$r\le R$ and~$\ell_n\le1$, we have
\begin{equation*}
|q_n(r)-q_n(R_n(s))|\ge
\frac{|r^2-R_n(s)^2|}{2(R^2+1)^2}.
\end{equation*}
The union of~$\{r>R\}$ and~$\{|r^2-R_n(s)^2|<\delta\}$ has~$\rho_0$-mass at most~$C\delta$ since~$\rho_0$ is bounded and compactly supported and~$r\dd r=\tfrac12\dd(r^2)$. We estimate its~$\mu_n$-mass by comparison with~$\rho_0$ and use the preceding lower bound on its complement. Thus
\begin{equation*}
\mu_n(A_n(s)\mathbin{\triangle}B_n(s))
\le\|\rho_n-\rho_0\|_1+C\delta+2(R^2+1)^2 H_n(s)/\delta.
\end{equation*}
Letting first~$n\to\infty$ and then~$\delta\downarrow0$, we see that the left-hand side tends to zero for almost every~$s\in(0,J_c)$. By the dominated convergence theorem, with~$M$ as a bound independent of~$s$ and~$n$, we obtain~$\int_{\R^3} |a_n-b_n|\dd\mu_n\to0$. This convergence holds for the whole sequence since the original subsequence was arbitrary. Also~$b_n\to j_0$ uniformly by~$\|m_{\rho_n}-m_0\|_\infty\le\|\rho_n-\rho_0\|_1$ and continuity of~$J$. By~\eqref{eq:boundedfields} and the Cauchy--Schwarz inequality, we have
\begin{align*}
\left|\int_{\R^3}\frac{(j_n-j_0)j_0}{r^2}\dd\mu_n\right|
&\le\left(\int_{\R^3}\frac{(j_n-a_n)^2}{r^2}\dd\mu_n\right)^{1/2}\sqrt M\|\boldsymbol{u}_0\|_\infty\\
&\quad+\|j_0/r^2\|_\infty\int_{\R^3}|a_n-j_0|\dd\mu_n\longrightarrow0.
\end{align*}
Since the internal and gravitational energies converge, it follows from~\eqref{eq:recover} that the limit superior of the kinetic energies is at most the kinetic energy of~$Z_0$. Expanding the square and using the preceding estimate, we obtain~$\int_{\R^3}|\boldsymbol{u}_n-\boldsymbol{u}_0|^2\dd\mu_n\to0$. Since~$\|\sqrt{\rho_n}-\sqrt{\rho_0}\|_2^2\le\|\rho_n-\rho_0\|_1$, this proves the lemma.
\end{proof}

\begin{proof}[Proof of Theorem~\ref{thm:onesided}]
To prove necessity, we first estimate~$\Delta_J(Z)$ in terms of the density and momentum. Let~$\boldsymbol{q}=\rho\boldsymbol{u}$, $\boldsymbol{q}_0=\rho_0\boldsymbol{u}_0$, $J_c=J(M)$ and~$\widehat j=\min\{J_c,\max\{j,0\}\}$. Integrating with respect to~$s$ in~\eqref{eq:shortfall}, we obtain
\begin{equation*}
\Delta_J(Z)\le J_c\|\rho-\rho_0\|_1+
\int_{\R^3}\min\{\rho,\rho_0\}|\widehat j-j_0|\dd\boldsymbol{x}.
\end{equation*}
On the support of~$\rho_0$, we have~$|\widehat j-j_0|\le r|\boldsymbol{u}-\boldsymbol{u}_0|$ and~$r$ is bounded. Since~$\rho|\boldsymbol{u}-\boldsymbol{u}_0|\le|\boldsymbol{q}-\boldsymbol{q}_0|+|\rho-\rho_0|\|\boldsymbol{u}_0\|_\infty$, we obtain
\begin{equation}\label{eq:thresholdcontrol}
\Delta_J(Z)\le C\inf_{a\in\R}\left(\|\rho-\tau_a\rho_0\|_1+
\|\boldsymbol{q}-\tau_a\boldsymbol{q}_0\|_1\right).
\end{equation}
Here we have used the invariance of~$\Delta_J$ under vertical translations. Convergence in~$d_E$ implies convergence of the momentum in~$L^1$ by the Cauchy--Schwarz inequality applied to the product~$\sqrt\rho\,(\sqrt\rho\,\boldsymbol{u})$. This proves necessity.

Conversely, suppose that~$\Delta_J(Z_n(t))$ tends to zero uniformly for~$0\le t<T_n$. Fix~$0<b<r_*/2$. By the convergence of the initial states to the orbit and~\eqref{eq:fieldestimate}, we have~$G(\rho_n(0))\to0$ and~$\cE(Z_n(0))\to\cE(Z_0)$. Since the proof of~\eqref{eq:fieldtime} is independent of the distribution constraint, $G(\rho_n(t))$ is continuous in~$t$. If~$G(\rho_n(t_n))=b$ for some~$t_n\in[0,T_n)$ along a subsequence, then~$Z_n(t_n)$ satisfies~\eqref{eq:recover} by the energy inequality. By Lemma~\ref{lem:recover}, we have~$G(\rho_n(t_n))\to0$, a contradiction. Hence~$G(\rho_n(t))<b$ for all~$0\le t<T_n$ and all sufficiently large~$n$. Applying the same lemma to any sequence of times~$t_n\in[0,T_n)$, we conclude that~$d_{E,\cO}(Z_n(t))$ tends to zero uniformly for~$0\le t<T_n$.

Finally, suppose that the momenta are continuous in time in the sense of distributions and that the essential suprema of~$\Delta_J(Z_n(t))$ over~$[0,T_n)$ tend to zero. For each~$n$, choose a null set~$E_n\subset[0,T_n)$ outside which~$\Delta_J(Z_n(t))$ is bounded by its essential supremum. If~$G(\rho_n(t))$ first reaches~$b$ at~$\tau_n$ along a subsequence, then by continuity there exists~$t\in(0,\tau_n)\setminus E_n$ such that~$b-1/n<G(\rho_n(t))<b$. This again contradicts Lemma~\ref{lem:recover}. Applying the lemma as above, we obtain uniform convergence to the orbit outside~$E_n$.

Let~$t_n\in[0,T_n)$ be arbitrary. For each fixed~$n$, take a sequence of times outside~$E_n$ converging to~$t_n$. At each of these times, choose a vertical translation for which the distance in~$d_E$ is within~$1/n$ of the infimum in~\eqref{eq:metricorb}. For each sufficiently large~$n$, the translation parameters are bounded along this sequence. Indeed, choose a smooth compactly supported test function with values in~$[0,1]$ whose integral against~$\rho_n(t_n)$ is greater than~$M/2$. If the translation parameters were unbounded, the integrals of this function against a subsequence of the translated equilibrium densities would tend to zero. This contradicts the continuity of the density in the sense of distributions, since the~$L^1$ distance between the densities is less than~$M/4$ for large~$n$.

Passing to a subsequence at fixed~$n$, we may assume that the translation parameters converge to~$a_n$. Denote the density and momentum of~$\tau_{a_n}Z_0$ by~$\rho_{*,n}$ and~$\boldsymbol{q}_{*,n}$. Write~$e_n=1/n+\sup_{t\in[0,T_n)\setminus E_n}d_{E,\cO}(Z_n(t))$. At each chosen time~$t$ with its corresponding translation~$a$, we have
\begin{align*}
\|\rho_n(t)-\tau_a\rho_0\|_1&\le e_n,\\
\|\boldsymbol{q}_n(t)-\tau_a\boldsymbol{q}_0\|_1
&\le \sqrt M\,e_n+\|\sqrt{\rho_0}\boldsymbol{u}_0\|_2\sqrt{e_n}.
\end{align*}
The second estimate follows by writing the momentum as a product and applying the Cauchy--Schwarz inequality. First let~$t$ tend to~$t_n$ for fixed~$n$. Since the translated reference functions converge in~$L^1$ and the solution pair converges in distributions, both bounds pass to the limit by lower semicontinuity of the~$L^1$ norm. Now let~$n\to\infty$. Since~$e_n\to0$, we obtain
\begin{equation*}
\|\rho_n(t_n)-\rho_{*,n}\|_1+
\|\boldsymbol{q}_n(t_n)-\boldsymbol{q}_{*,n}\|_1\longrightarrow0.
\end{equation*}
By~\eqref{eq:thresholdcontrol}, we have~$\Delta_J(Z_n(t_n))\to0$. Lemma~\ref{lem:recover} now gives the conclusion at~$t_n$.
\end{proof}

\section{Slowly rotating equilibria}\label{sec:applications}
We construct two families of equilibria near a spherical star. In the first family, we prescribe the specific angular momentum as a function of cylindrical mass. In the second, we prescribe a constant angular velocity in the fluid. We first verify the exterior inequality and study the behavior of~$L$ near the total mass. We then construct both families on a fixed ball. In Sect.~\ref{sec:families}, we derive the stability criteria.

\subsection{The exterior inequality for small rotation}\label{subsec:exterior}
The quadratic form in~\eqref{eq:Q} concerns perturbations inside the star. For equilibria close to a spherical star, we verify the exterior inequality in~\eqref{eq:W} directly, without assuming energy minimality.

\begin{proposition}\label{prop:exterior}
Let~$\rho_*$ be the density of a nonrotating spherical star of radius~$R$, with potential~$V_*$ and boundary value~$\lambda_*=V_*(R)<0$. Consider a family of rotating equilibria~$\rho_\epsilon$ for which the interior stationary relation holds. Assume the following conditions.
\begin{enumerate}[label=\textup{(\alph*)},leftmargin=2.8em]
\item The densities and their masses are uniformly bounded, and all the densities are supported in a fixed ball. Their positivity sets are star-shaped with radial boundaries~$R_\epsilon(\boldsymbol{\omega})$ satisfying \mbox{$\sup_{\boldsymbol{\omega}}|R_\epsilon(\boldsymbol{\omega})-R|\to0$}.
\item~$V_\epsilon\to V_*$ uniformly on~$\R^3$ and in~$C^1$ on a fixed annulus containing~$\partial B_R$.
\item The squared angular momentum profiles satisfy~$0\le L_\epsilon(s)\le C\epsilon^2s^2$ on their respective mass intervals, and~$\rho_\epsilon$ tends continuously to zero at the boundary of its positivity set.
\end{enumerate}
Then, for sufficiently small~$\epsilon$, the stationary constants satisfy~$\lambda_\epsilon<0$ and the exterior inequality in~\eqref{eq:W} holds.
\end{proposition}
\begin{proof}
Write~$m_\epsilon=m_{\rho_\epsilon}$ and define~$\Psi_\epsilon$ by~\eqref{eq:steadydata} with~$L_\epsilon$ and~$m_\epsilon$ in place of~$L$ and~$m_0$. The uniform bounds on the densities and their supports give~$m_\epsilon(r)\le C\min\{r^2,1\}$. Hence
\begin{equation*}
\|\Psi_\epsilon\|_\infty=\Psi_\epsilon(0)
\le C\epsilon^2\left(\int_0^1r\dd r+\int_1^\infty r^{-3}\dd r\right)
\le C\epsilon^2.
\end{equation*}
At the boundary, the interior equation and~$\Phi'(0)=0$ give~$\lambda_\epsilon=V_\epsilon+\Psi_\epsilon$. The preceding estimate and assumptions~(a)--(b) yield~$\lambda_\epsilon\to\lambda_*<0$.

Choose~$\eta>0$ small enough that~$V_*'(s)$ has a positive lower bound on~$[R-\eta,R+2\eta]$. Along a ray~$\boldsymbol{x}=s\boldsymbol{\omega}$, with polar angle~$\vartheta$ and~$r=s\sin\vartheta$,
\begin{equation*}
\partial_s(V_\epsilon+\Psi_\epsilon)
=\partial_sV_\epsilon-
\frac{L_\epsilon(m_\epsilon(r))}{r^3}\sin\vartheta.
\end{equation*}
The second term is uniformly~$O(\epsilon^2)$ on the annulus. Indeed, for~$r>0$ its absolute value is at most~$C\epsilon^2\min\{r^2,r^{-2}\}/s$, and the bound extends to the axis by continuity. The first term has a positive lower bound for small~$\epsilon$. Thus the effective potential increases strictly along each ray from its boundary value~$\lambda_\epsilon$ until~$s=R+2\eta$. This proves the exterior inequality in the annulus.

For~$s\ge R+2\eta$, spherical symmetry and the Newtonian exterior potential give
\begin{equation*}
V_*(s)-\lambda_*\ge V_*(R+2\eta)-\lambda_*>0.
\end{equation*}
Since~$V_\epsilon$ converges uniformly to~$V_*$, $\lambda_\epsilon\to\lambda_*$, and~$\Psi_\epsilon\ge0$, we have~$V_\epsilon+\Psi_\epsilon>\lambda_\epsilon$ for~$s\ge R+2\eta$ and sufficiently small~$\epsilon$.
\end{proof}

The density estimate in the physical vacuum condition~\cite{LW}, together with the corresponding gradient bound, gives weighted integrability of the translation mode. If the density and its gradient satisfy
\begin{equation}\label{eq:vacuum}
\rho_0\asymp d^{\alpha},\qquad
|\nabla\rho_0|\lesssim d^{\alpha-1},\qquad
\alpha=\frac1{\gamma_0-1},\quad d=\dist(\boldsymbol{x},\partial\Omega),
\end{equation}
near the boundary, then the pressure asymptotics give
\begin{equation*}
w|\partial_z\rho_0|^2\lesssim d^{\alpha\gamma_0-2}
=d^{(2-\gamma_0)/(\gamma_0-1)}.
\end{equation*}
Since~$\gamma_0<2$, the exponent is positive. Thus~$h\in\cX$.

\subsection{Rigid rotation and the singularity at the outermost cylinder}\label{subsec:rigid}
A regular angular-velocity profile need not induce a~$C^1$ function~$L$ on the closed mass interval. Suppose that~$\Sigma_0(r)>0$ for~$0<r<R_c$, where~$R_c$ is the maximal cylindrical radius, and that~$j_0^2$ is strictly increasing. Writing~$r=r(s)$ for the inverse of~$m_0$, we obtain
\begin{equation}\label{eq:profilederivative}
L(s)=j_0(r(s))^2,
\qquad L'(m_0(r))=\frac{\partial_rj_0(r)^2}{2\pi r\Sigma_0(r)}.
\end{equation}
The column density tends to zero as~$r\uparrow R_c$, so~$L'(m_0(r))$ may diverge. Conditions~\eqref{eq:L} and~\eqref{eq:T} allow this singularity.

If~$\Sigma_0$ is bounded away from zero near the axis, $j_0=O(r^2)$, and~$\partial_rj_0^2=O(r^3)$, then~$m_0\asymp r^2$ and~\eqref{eq:profilederivative} gives~$L'(s)=O(s)$ near~$s=0$. In particular, the required condition near the axis holds for rigid rotation~$j_0(r)=\omega r^2$.

Lin and Wang~\cite{LW} estimated the column density and the weighted integral in the linearized problem. For perturbations of zero mass, we adapt the argument of Cheng, Lin, and Wang~\cite{CLW} to estimate the mass in the outer cap for a general increasing profile~$j_0^2$.

\begin{proposition}\label{prop:formdomain}
Assume~\eqref{eq:P}--\eqref{eq:asymptotic} and~\eqref{eq:L}. Let~$\rho_0\in C_c^1(\R^3)$ and~$j_0$ be as in~\eqref{eq:steadydata}. Suppose~$\Sigma_0(r)>0$ for every~$0<r<R_c$ and~$j_0^2$ is strictly increasing there. Assume that~$\Omega$ has a nondegenerate equatorial boundary at~$r=R_c$, that the physical-vacuum behavior~\eqref{eq:vacuum} holds, and that the corresponding column and weighted-cap estimates are
\begin{equation}\label{eq:cap}
\Sigma_0(r)\asymp (R_c-r)^{\alpha+1/2},\qquad
\int_{\Omega\cap\{r(\boldsymbol{x})>r\}}w^{-1}\dd \boldsymbol{x}
\le C(R_c-r)^{\alpha+1/2}
\end{equation}
for~$r$ close to~$R_c$. Suppose also that~$\partial_rj_0^2$ is bounded near~$R_c$. Near the axis, we assume that~$\Sigma_0$ is bounded below and that~$j_0=O(r^2)$ and~$\partial_rj_0^2=O(r^3)$. Assume that~$r\mapsto L'(m_0(r))$ is bounded on compact subintervals of~$(0,R_c)$. Then
\begin{equation}\label{eq:formbounded}
\int_{I_0}\frac{L'(m_0)m_f^2}{r^3}\dd r
\le C\|f\|_\cX^2
\qquad\left(f\in\cX,\ \int_\Omega f\dd \boldsymbol{x}=0\right).
\end{equation}
In particular, $\cT_L=\{f\in\cX:\int_\Omega f\dd \boldsymbol{x}=0\}$.
\end{proposition}
\begin{proof}
Near the axis, boundedness of~$w^{-1}$ and compact support give
\begin{equation*}
|m_f(r)|^2\le\|f\|_\cX^2
\int_{\Omega\cap\{r(\boldsymbol{x})<r\}}w^{-1}\dd \boldsymbol{x}
\le Cr^2\|f\|_\cX^2.
\end{equation*}
By~\eqref{eq:L} and~\eqref{eq:m0axis}, $L'(m_0(r))=O(r^2)$, so the integrand in~\eqref{eq:formbounded} is bounded by~$Cr\|f\|_\cX^2$ there. On each compact subinterval of~$(0,R_c)$, the same Cauchy--Schwarz estimate applies and the weight~$L'(m_0(r))/r^3$ is bounded.

Near~$R_c$, the zero-mass constraint and the Cauchy--Schwarz inequality on the outer cap give
\begin{equation*}
|m_f(r)|^2=\left|\int_{\Omega\cap\{r(\boldsymbol{x})>r\}}f\dd \boldsymbol{x}\right|^2
\le\|f\|_\cX^2
\int_{\Omega\cap\{r(\boldsymbol{x})>r\}}w^{-1}\dd \boldsymbol{x}.
\end{equation*}
By~\eqref{eq:profilederivative} and~\eqref{eq:cap}, we have
\begin{equation*}
L'(m_0(r))\le C(R_c-r)^{-\alpha-1/2}.
\end{equation*}
For~$r$ close to~$R_c$, we combine these estimates to obtain
\begin{equation*}
\frac{L'(m_0(r))m_f(r)^2}{r^3}
\le C(R_c-r)^{-\alpha-1/2}(R_c-r)^{\alpha+1/2}\|f\|_\cX^2
=C\|f\|_\cX^2 .
\end{equation*}
Integration over the three intervals proves~\eqref{eq:formbounded}.
\end{proof}

The estimates in~\eqref{eq:cap} follow, for example, when a meridional cross-section near the equator has boundary~$r=R_c-\chi(z)$, with~$\chi(0)=\chi'(0)=0$ and~$0<c\le\chi''\le C$, and the cap is contained in this chart. Indeed, put~$t=R_c-r$. Then~$d\asymp t-\chi(z)$ inside the cap. For each~$b\ge0$,
\begin{equation*}
\int_{\{\chi(z)<t\}}(t-\chi(z))^b\dd z\asymp t^{b+1/2},
\end{equation*}
by the upper bound~$|z|\le C_1\sqrt t$ on the section and the lower bound~$t-\chi(z)\ge t/2$ for~$|z|\le c_1\sqrt t$. Taking~$b=\alpha$ gives the column estimate. Since~$w^{-1}\asymp d^{\alpha(2-\gamma_0)}=d^{\alpha-1}$, the other integral in~\eqref{eq:cap} is bounded by~$C\int_0^t s^{\alpha-1/2}\dd s=C't^{\alpha+1/2}$.

For rigid rotation, the change of variables in~\eqref{eq:profilederivative} is determined by the star itself. In particular, the vacuum extension in~\eqref{eq:steadydata} has~$j_0(r)=J(M)$ for~$r\ge R_c$. For rigid rotation, we prove stability directly on~$\cT_L$ without using either of the estimates in~\eqref{eq:cap}.

\subsection{A construction on a fixed ball}\label{subsec:fixedball}
We follow Jang and Makino~\cite{JM} in formulating the enthalpy equation on a fixed ball. They also treated the case in which the specific angular momentum is prescribed as a function of cylindrical mass.

Write~$H=\Phi'$ and extend the inverse of~$H$ by zero on the negative half-line. Thus
\begin{equation}\label{eq:inverse}
F_H(u)=
\begin{cases}
H^{-1}(u),&u>0,\\
0,&u\le0 .
\end{cases}
\qquad
F_H'(u)=
\begin{cases}
1/\Phi''(F_H(u)),&u>0,\\
0,&u\le0 .
\end{cases}
\end{equation}
Indeed, $H(s)\asymp s^{\gamma_0-1}$ near zero and~$H(s)\to\infty$ as~$s\to\infty$. Since~$\gamma_0<2$, both~$F_H(u)/u$ and~$F_H'(u)$ tend to zero as~$u\downarrow0$. In particular, $F_H\in C^1(\R)$.

Let~$\rho_\mu^0$ be the spherical nonrotating star of central density~$\mu$, radius~$R(\mu)$, and mass~$M^0(\mu)$. We consider the branch of compactly supported stars parametrized by~$0<\mu<\mu_{\max}$ in~\cite{LZ}. Put
\begin{equation}\label{eq:ratio}
\Lambda(\mu)=-M^0(\mu)/R(\mu),\qquad
U_\mu^0=\Lambda(\mu)-V_{\rho_\mu^0}.
\end{equation}
Then~$\rho_\mu^0=F_H(U_\mu^0)$ and~$\partial_s U_\mu^0(R(\mu))=-M^0(\mu)/R(\mu)^2$, where~$s=|\boldsymbol{x}|$. The solution of the radial initial value problem is~$C^1$ in the central density. Together with transversality at the boundary, this implies that~$R$ and~$M^0$ are~$C^1$~\cite{LZ}. We denote the first critical density of~$M^0/R$ by~$\widetilde\mu$, taking~$\widetilde\mu=\mu_{\max}$ if there is none.

We first show that~$\widetilde\mu>0$ and that~$\Lambda'<0$ on~$(0,\widetilde\mu)$. Put~$\alpha=H(\mu)$ and~$n=1/(\gamma_0-1)$. In the scaling of~\cite{LZ},
\begin{equation*}
U_\mu^0(s)=\alpha\theta_\alpha(\alpha^{(n-1)/2}s),\qquad
-\Delta\theta_\alpha=G_\alpha(\theta_\alpha),\qquad
G_\alpha(y)=4\pi\alpha^{-n} F_H(\alpha y).
\end{equation*}
Here~$\theta_\alpha(0)=1$ and~$\theta_\alpha'(0)=0$. Writing~$C_0=((\gamma_0-1)/k_0)^n$, we have~$F_H(y)\sim C_0 y^n$ and~$F_H^\prime(y)\sim n C_0 y^{n-1}$ as~$y\downarrow0$ by~\eqref{eq:asymptotic} and~\eqref{eq:inverse}. Thus~$G_\alpha\to G_0=4\pi C_0(y_+)^n$ in~$C^1([0,1])$, where~$y_+=\max\{y,0\}$. The convergence argument in~\cite{LZ} gives~$\theta_\alpha\to\theta_0$ in~$C^1$ on bounded intervals, and the first zero~$S_\alpha$ tends to that of the limiting Lane--Emden solution. At the surface, $M^0/R=-\alpha S_\alpha\theta_\alpha'(S_\alpha)\to0$.

To rule out an accumulation of critical points at zero, we follow the argument of Lin and Zeng~\cite{LZ} and set~$b_\alpha=G_\alpha'(\theta_\alpha)$. These coefficients vanish outside a common ball and converge uniformly. In particular,
\begin{equation*}
\left|\int_{\R^3}(b_\alpha-b_0)uv\dd \boldsymbol{x}\right|
\le \|b_\alpha-b_0\|_{3/2}\|u\|_6\|v\|_6
=o(1)\|\nabla u\|_2\|\nabla v\|_2 .
\end{equation*}
The operator~$-\Delta-b_0$ is an isomorphism from the radial subspace of~$\dot H^1$ onto its dual. Since~$b_0$ has compact support, the Rellich compactness theorem on bounded domains implies that multiplication by~$b_0$ is compact from this space into its dual. The kernel of~$-\Delta-b_0$ is trivial by the result of Lin and Zeng~\cite{LZ} for the limiting polytrope. Invertibility persists for small~$\alpha$. After undoing the scaling, we apply the same criterion to obtain~$(M^0/R)'\ne0$ there. Since~$M^0/R>0$ and the ratio tends to zero with the central density, its derivative is positive before the first critical point.

We next determine the negative index and kernel of the density form at a spherical star. For a density~$\rho$ with positivity set~$\Omega_\rho$, write~$X_\rho=L^2_{\rm ax}(\Omega_\rho,\Phi''(\rho)\dd \boldsymbol{x})$ and
\begin{equation}\label{eq:bare}
\mathfrak h_\rho(f,g)
=\int_{\Omega_\rho}\Phi''(\rho)fg\dd \boldsymbol{x}+\int_{\Omega_\rho} f V_g\dd \boldsymbol{x} .
\end{equation}
The index~$n^-$ is the maximal dimension of a subspace on which a form is negative definite. For~$0<\mu<\widetilde\mu$,
\begin{equation}\label{eq:sphindex}
n^-(\mathfrak h_{\rho_\mu^0})=1,\qquad
\ker\mathfrak h_{\rho_\mu^0}=\spn\{\partial_z\rho_\mu^0\}.
\end{equation}
To justify the restriction to axisymmetric functions, we use the results of Lin and Zeng~\cite{LZ} on the index and kernel of the potential operator~$-\Delta-4\pi F_H'(U_\mu^0)$. The negative spectral subspace consists of radial functions. The radial kernel vanishes since~$\Lambda'(\mu)\ne0$, and the radial index is one. The three translations span the kernel in degree one, and the quadratic form is positive on all higher spherical harmonic modes. For clarity, put~$a=F_H'(U_\mu^0)$ and define~$T\varphi=\sqrt{4\pi a}\,\varphi$ from~$\dot H^1_{\rm ax}(\R^3)$, with the gradient norm, to~$L^2_{\rm ax}(\{\rho_\mu^0>0\})$. The map is compact by local compactness and the bounded support of~$a$. The potential form corresponds to~$I-T^*T$. Under the isometry~$u\mapsto f=\sqrt a\,u$, the density form corresponds to~$I-TT^*$, since~$TT^*u=-\sqrt a\,V_{\sqrt a\,u}$. The positive eigenvalues of~$T^*T$ and~$TT^*$ agree with multiplicities, and the maps preserve spherical harmonic modes. Among the translation modes, only the~$z$ derivative is axisymmetric. This proves~\eqref{eq:sphindex} for the pressure assumptions~\eqref{eq:P}--\eqref{eq:asymptotic}.

Consider the following two prescriptions for the specific angular momentum in the fluid, with rotation parameter~$\epsilon>0$.
\begin{equation}\label{eq:family}
j_{\mu,\epsilon}(r)=
\begin{cases}
\epsilon j_*(m_{\rho_{\mu,\epsilon}}(r),M_{\mu,\epsilon})
&\text{in the prescribed distribution case},\\
\epsilon r^2&\text{in the rigid case},
\end{cases}
\qquad M_{\mu,\epsilon}=\int_{\R^3}\rho_{\mu,\epsilon}\dd \boldsymbol{x} .
\end{equation}
In the first case we impose~\eqref{eq:jstar}. Lin and Wang~\cite{LW} studied both prescribed distributions and prescribed angular velocities. Rigid rotation corresponds to a constant angular velocity. With the three-dimensional total mass as the second argument in both profiles, the factor~$2\pi$ in our cylindrical mass gives~$j_*(s,q)=j_{\rm LW}(s/(2\pi),q)$. For the construction on a fixed ball under rigid rotation, see Cheng, Lin, and Wang~\cite{CLW}. We give the construction to establish joint differentiability in the parameters and to specify the extension into the vacuum.

\begin{proposition}\label{prop:branch}
Assume~\eqref{eq:P}--\eqref{eq:asymptotic}. Fix a compact interval~$I\subset(0,\widetilde\mu)$. For all sufficiently small~$\epsilon>0$, each prescription in~\eqref{eq:family}, subject to~\eqref{eq:jstar} in the first case, gives a branch of axisymmetric equilibria even in~$z$. The densities belong to~$C_c^1$, satisfy~$\rho_{\mu,\epsilon}(0)=\mu$, and have support in a fixed ball. Together with their induced profiles they satisfy~\eqref{eq:L} and~\eqref{eq:W}. As a map into the space of continuous functions on this ball, the density is~$C^1$ in~$(\mu,\epsilon)$ through~$\epsilon=0$, with~$\rho_{\mu,0}=\rho_\mu^0$. The convergence as~$\epsilon\to0$ holds in the spatial~$C^1$ norm, uniformly for~$\mu\in I$.
\end{proposition}
\begin{proof}
\emph{Step 1. The enthalpy equation.}
Work first near a fixed~$\mu\in I$. Choose~$B=B_S$ with~$S>R(\mu)$ and let~$Y$ consist of the continuous, axisymmetric, $z$-even functions on~$\overline B$, with the supremum norm. For~$v\in Y$ put
\begin{equation*}
Nv(\boldsymbol{x})=\int_B\frac{v(\boldsymbol{y})}{|\boldsymbol{x}-\boldsymbol{y}|}\dd \boldsymbol{y},\qquad M_v=\int_B v\dd \boldsymbol{x} .
\end{equation*}
We extend the densities by zero outside~$B$. Set~$D=j_*^2$. Define
\begin{equation*}
C(v)(r)=
\begin{cases}
\displaystyle\int_0^r D(m_v(t),M_v)t^{-3}\dd t&\text{for a prescribed distribution},\\
r^2/2&\text{for rigid rotation}.
\end{cases}
\end{equation*}
We seek a signed enthalpy~$U\in Y$ solving
\begin{equation}\label{eq:IFT}
U=H(\mu)+Nv-Nv(0)+\epsilon^2 C(v),\qquad v=F_H(U).
\end{equation}
The map~$U\mapsto v$ is~$C^1$ by uniform continuity of~$F_H'$ on bounded intervals. In the first case, we write~$D_i=\partial_iD$. Near~$s=0$, uniformly for~$q$ in a compact subset of~$(0,\infty)$,
\begin{equation}\label{eq:Daxis}
j_*=O(s^{1+\nu}),\quad \partial_1j_*,\partial_2j_*=O(s^\nu),
\qquad D_i=O(s^{1+2\nu}).
\end{equation}
Here~$\partial_2j_*(0,q)=0$ follows by differentiating~$j_*(0,q)=0$. For~$k\in Y$, $|m_k(t)|\le 2\pi S t^2\|k\|_\infty$ and~$|M_k|\le |B|\|k\|_\infty$. Thus for~$\delta v=F_H'(U)\varphi$ the derivative of~$C(F_H(U))$ in the direction~$\varphi$ is
\begin{equation*}
\int_0^r
\frac{D_1(m_v(t),M_v)m_{\delta v}(t)+D_2(m_v(t),M_v)M_{\delta v}}{t^3}\dd t .
\end{equation*}
On a bounded neighborhood of~$U_\mu^0$ with~$M_v$ bounded away from zero, the integrand near the axis is bounded by~$Ct^{-1+4\nu}\|\varphi\|_\infty$. Away from the axis, the coefficients depend continuously on~$U$ in the supremum norm. Together with the integrable bound near the axis, this gives continuity of the derivative in operator norm. Integrating the directional derivative along line segments in~$Y$ proves Fr\'echet differentiability.

\emph{Step 2. Invertibility.}
We subtract the right-hand side of~\eqref{eq:IFT} from the left-hand side. At~$(U_\mu^0,\mu,0)$, the derivative of this difference with respect to~$U$ is
\begin{equation*}
\varphi\longmapsto\varphi-N(a\varphi)+N(a\varphi)(0),\qquad a=F_H'(U_\mu^0).
\end{equation*}
It is the identity plus a compact operator. Indeed,
\begin{equation}\label{eq:potentialuniform}
\|Nv\|_{C^1(\overline B)}\le
\|v\|_\infty\int_{B_{2S}}\big(|\boldsymbol{y}|^{-1}+|\boldsymbol{y}|^{-2}\big)\dd \boldsymbol{y} .
\end{equation}
Continuity of translations in~$L^1$ for the truncated kernels gives continuity of the gradient. The uniform bound above yields equicontinuity and hence compactness in the supremum norm. If~$\varphi$ lies in the kernel, then~$\varphi(0)=0$. Its spherical average~$\bar\varphi$ solves
\begin{equation*}
(s^2\bar\varphi')'=-4\pi s^2 a\bar\varphi,\qquad
\bar\varphi(0)=\bar\varphi'(0)=0 .
\end{equation*}
Integrating twice gives~$\sup_{[0,s]}|\bar\varphi|\le (2\pi/3)s^2\|a\|_\infty\sup_{[0,s]}|\bar\varphi|$. Thus~$\bar\varphi$ vanishes near zero and then on~$[0,S]$ by uniqueness away from zero. In particular, $N(a\varphi)(0)=4\pi\int_0^S s a(s)\bar\varphi(s)\dd s=0$. Now~$f=a\varphi$ satisfies
\begin{equation*}
\int_{\{\rho_\mu^0>0\}}\Phi''(\rho_\mu^0)f^2\dd \boldsymbol{x}=\int_B a\varphi^2\dd \boldsymbol{x}<\infty,
\qquad \Phi''(\rho_\mu^0)f+V_f=\varphi-Nf=0
\end{equation*}
in the fluid. By~\eqref{eq:sphindex} and evenness, $f=0$ and~$\varphi=0$. The Fredholm alternative gives invertibility.

\emph{Step 3. The free surface.}
The implicit function theorem gives a locally unique~$C^1$ branch in~$Y$. At~$\epsilon=0$, the spherical solutions of the radial initial value problem lie on these branches by local uniqueness. The branches agree on overlaps for small~$|\epsilon|$. More explicitly, take finitely many smaller closed parameter intervals covering~$I$ inside the local charts. If two branches disagreed along a sequence with~$\epsilon\to0$, a subsequence of the central densities would converge to a point of the overlap, contradicting local uniqueness there. We may take~$S>\max_I R$ and use the same ball throughout.

By~\eqref{eq:potentialuniform}, $Nv\to N\rho_\mu^0$ in~$C^1$. For a prescribed distribution, we have~$|\partial_r C(v)|\le Cr$ near the axis since~$D(m_v,M_v)\le C m_v^2$ there. Away from the axis this derivative is bounded uniformly, and in the rigid case it equals~$r$. Hence~\eqref{eq:IFT} gives~$U\to U_\mu^0$ in~$C^1$, and~\eqref{eq:inverse} gives the same convergence for~$v$. The spherical enthalpy is positive inside~$B_{R(\mu)}$, negative outside its closure, and strictly decreasing near its zero. Thus, on each ray, $U$ has a unique zero~$R_{\mu,\epsilon}(\boldsymbol{\omega})$, with
\begin{equation*}
\sup_{\boldsymbol{\omega}}|R_{\mu,\epsilon}(\boldsymbol{\omega})-R(\mu)|
\le C\|U-U_\mu^0\|_\infty .
\end{equation*}
The estimate follows from the lower bound on~$|\partial_s U_\mu^0|$ in the boundary annulus. All bounds are uniform by the finite covering above. The density vanishes on a collar of~$\partial B$, so its zero extension is~$C_c^1$.

\emph{Step 4. The angular momentum profile and the exterior.}
For both rotation laws, write~$m=m_v$ and~$\Sigma(r)=\int_\R v(r,z)\dd z$. For the prescribed distribution, take
\begin{equation}\label{eq:fixedmember}
L(s)=\epsilon^2D(s,M_{\mu,\epsilon}),\qquad 0\le s\le M_{\mu,\epsilon}.
\end{equation}
Then~\eqref{eq:Daxis} gives~\eqref{eq:L} and~$L(s)\le C\epsilon^2s^2$. For rigid rotation, let~$R_c$ be the largest cylindrical radius of the support. Since the fluid region is connected and contains the origin, it meets each cylindrical surface of radius~$0<r<R_c$. Thus~$\Sigma(r)>0$. There are~$b,c>0$ independent of the parameters with~$v\ge c$ in~$B_{2b}$. Consequently
\begin{equation*}
m(r)\ge 2\pi bc\min\{r,b\}^2\ge c_1 r^2\quad(0\le r\le R_c\le S).
\end{equation*}
For~$L(m(r))=\epsilon^2r^4$ this gives~$L(s)\le C\epsilon^2s^2$. Moreover,
\begin{equation}\label{eq:rigidder}
L'(m(r))=\frac{2\epsilon^2r^2}{\pi\Sigma(r)}>0 ,
\end{equation}
which is~$O(\epsilon^2m(r))$ near zero. At the outermost cylinder, $L$ extends continuously with value~$\epsilon^2 R_c^4$.

In both cases the potential~$\Psi$ of~\eqref{eq:steadydata} satisfies~$\Psi(0)-\Psi(r)=\epsilon^2 C(v)(r)$ in the fluid. Hence~\eqref{eq:IFT} gives the interior equation with
\begin{equation}\label{eq:lambda}
\lambda=H(\mu)-Nv(0)+\Psi(0).
\end{equation}
For~$|\boldsymbol{x}|\ge2S$ the difference between the Newtonian potentials is bounded in absolute value by~$\|v-\rho_\mu^0\|_1/S$. On~$B_{2S}$, we use~\eqref{eq:potentialuniform} with~$B_{3S}$ in the integral. These bounds and the surface estimate verify all hypotheses of Proposition~\ref{prop:exterior}. Its positive lower bounds on the annulus and in the far field can be chosen uniformly on~$I$, since~$R(\mu)$ and~$M^0(\mu)$ are continuous and strictly positive there. This proves~\eqref{eq:W}.

To verify the cap estimates~\eqref{eq:cap}, set~$g=v-\rho_\mu^0$ and extend~$g$ by zero. Since~$g$ vanishes near~$\partial B$, the extension is~$C^1$. For~$\boldsymbol{x}\in B$, a change of variables gives
\begin{equation*}
Ng(\boldsymbol{x})=\int_{B_{2S}}\frac{g(\boldsymbol{x}-\boldsymbol{y})}{|\boldsymbol{y}|}\dd \boldsymbol{y},\qquad
\partial_j Ng(\boldsymbol{x})=\int_{B_{2S}}\frac{\partial_j g(\boldsymbol{x}-\boldsymbol{y})}{|\boldsymbol{y}|}\dd \boldsymbol{y}
=N(\partial_j g)(\boldsymbol{x}).
\end{equation*}
The difference quotients of the integrand are bounded by~$\|\nabla g\|_\infty/|\boldsymbol{y}|$. Applying~\eqref{eq:potentialuniform} to~$g$ and each~$\partial_j g$, we obtain
\begin{equation*}
\|Nv-N\rho_\mu^0\|_{C^2(\overline B)}
\le C_S\|v-\rho_\mu^0\|_{C^1(\overline B)}\longrightarrow0 .
\end{equation*}
For the prescribed profile, $m'(r)=2\pi r\Sigma(r)=O(r)$ and~\eqref{eq:Daxis} yield
\begin{equation*}
C(v)''(r)=\frac{D_1(m(r),M_v)m'(r)}{r^3}
           -3\frac{D(m(r),M_v)}{r^4}=O(r^{4\nu}),\qquad
C(v)'(r)/r=O(r^{4\nu}).
\end{equation*}
These are the eigenvalues of the Hessian of~$C(v)$ in the radial and azimuthal directions, respectively. For both rotation laws, $\epsilon^2 C(v)\to0$ in~$C^2$. Transversality then gives convergence of the radial graphs in~$C^2$. Near the equator the spherical graph~$r=(R^2-z^2)^{1/2}$ has strictly negative second derivative. The perturbed graph is even, has its unique maximum at zero, and satisfies the bounds on~$\chi''$ above. Finally, $U\asymp\dist(\boldsymbol{x},\partial\Omega_v)$ on the inner collar, and~$F_H(u)\asymp u^{1/(\gamma_0-1)}$, $F_H'(u)\asymp u^{1/(\gamma_0-1)-1}$ near zero. This gives~\eqref{eq:vacuum} and hence~\eqref{eq:cap}.
\end{proof}

\section{Stability of slowly rotating stars}\label{sec:families}
The density form~\eqref{eq:bare} has index one at the spherical star. We show that the unrestricted form associated with each rotation law retains this index under slow rotation. For a prescribed distribution of specific angular momentum, differentiation with respect to the central density gives a criterion for positivity modulo translations under the mass constraint. For rigid rotation, a dilation reveals the stabilizing effect of rotation at the critical polytropic exponent.

\subsection{The index on a fixed space}\label{subsec:index}
For an equilibrium~$\rho=\rho_{\mu,\epsilon}$ given by Proposition~\ref{prop:branch}, write~$X=X_\rho$, $\ell(f)=\int_{\Omega_\rho} f\dd \boldsymbol{x}$, and~$h=\partial_z\rho$. We use two unrestricted forms on~$X$. For a prescribed distribution, let~$D=j_*^2$ and set
\begin{equation}\label{eq:extend}
\begin{aligned}
K(f,g)&=\mathfrak h_\rho(f,g)+\epsilon^2
\int_0^\infty D_1(m_\rho(r),M_{\mu,\epsilon})
                  m_f(r)m_g(r)\frac{\dd r}{r^3}.
\end{aligned}
\end{equation}
Here a subscript on~$D=j_*^2$ denotes a partial derivative. The contribution from~$r>R_c$ is~$\epsilon^2D_1(M,M)\ell(f)\ell(g)/(2R_c^2)$, where~$M=M_{\mu,\epsilon}$. In particular, $K(f,f)=\cQ(f)$ for~$\ell(f)=0$. For rigid rotation, we take~$K=\mathfrak h_\rho$ and retain the rotation term separately on~$\cT_L$.

Lin and Wang~\cite{LW} obtained the corresponding even and odd decompositions under their hypotheses. Following Cheng, Lin, and Wang~\cite{CLW}, we represent the density form on a fixed ball. We estimate the additional rotational term separately.

\begin{lemma}\label{lem:index}
For all sufficiently small~$\epsilon$ and all~$\mu\in I$, the restriction of~$K$ to the even subspace has index one. The inverse of this restriction, viewed as a map from the dual of the even subspace to the even subspace, is uniformly bounded in both parameters. The restriction of~$K$ to the odd subspace is nonnegative with kernel~$\spn\{h\}$. For a prescribed distribution, we have~$\cT_L=\ker\ell$ in~$X$.
\end{lemma}
\begin{proof}
Let~$a_\epsilon=\sqrt{F_H'(U)}$ on~$B$ and~$a_0=\sqrt{F_H'(U_\mu^0)}$. Write~$f=a_\epsilon u$ with~$u$ in the fixed space~$L^2_{\rm ax}(B)$. Each~$f\in X$ has a unique such representation with~$u=0$ in the vacuum, and then~$\|u\|_2=\|f\|_X$. Extend the transformed form by the identity on the vacuum. Its density part is
\begin{equation*}
\|u\|_2^2-\int_B a_\epsilon u\,N(a_\epsilon u)\dd \boldsymbol{x} .
\end{equation*}
The difference from its value at~$\epsilon=0$ is bounded in absolute value by
\begin{equation*}
\|N\|_{2\to2}(\|a_\epsilon\|_\infty+\|a_0\|_\infty)
\|a_\epsilon-a_0\|_\infty\|u\|_2^2=o(1)\|u\|_2^2
\end{equation*}
by Proposition~\ref{prop:branch}. The rotation integral in~\eqref{eq:extend} is also a bounded perturbation. Indeed, $|m_f(r)|\le C\min\{r,1\}\|u\|_2$ by Cauchy--Schwarz in~$B$, and~$|D_1(m_\rho(r),M)|\le C\min\{r^2,1\}$ by~\eqref{eq:Daxis}. Thus
\begin{equation*}
\int_0^\infty |D_1(m_\rho(r),M)|\,m_f(r)^2\,\frac{\dd r}{r^3}
\le C\|u\|_2^2\left(\int_0^1r\dd r+\int_1^\infty r^{-3}\dd r\right).
\end{equation*}
Hence, for a prescribed distribution, the rotational integral is finite for every~$f\in X$, so~$\cT_L=\ker\ell$. Polarization and the factor~$\epsilon^2$ in~\eqref{eq:extend} give convergence in operator norm for both rotation laws.

At~$\epsilon=0$ the transformed operator is the identity minus a compact self-adjoint operator by the kernel estimate in Lemma~\ref{lem:compactness}. By~\eqref{eq:sphindex}, the even restriction has one simple negative eigenvalue and the odd restriction has a simple eigenvalue at zero. The rest of the spectrum in each subspace is positive. The separation of these spectral sets is uniform on~$I$ by norm continuity in~$\mu$ and compactness. Indeed, let~$\delta$ be the distance from a separating contour to the spectrum. For a perturbation of norm~$<\delta/2$, the Neumann series for the perturbed resolvent converges on this contour and bounds its norm by~$2/\delta$. The corresponding spectral projections vary continuously in norm and retain their finite ranks, since projections at distance less than one are injective on each other's ranges. A finite cover of~$I$ gives a common perturbation size.

Thus the even restriction retains one negative eigenvalue. The norm of the inverse of this restriction is bounded by the reciprocal of the spectral gap at zero. On the odd subspace, the simple eigenvalue at zero persists. Indeed, $m_h=0$ and~\eqref{eq:wh} give
\begin{equation}\label{eq:exactkernel}
K(h,f)=\int_{\Omega_\rho}(\Phi''(\rho)h+V_h)f\dd \boldsymbol{x}=0\qquad(f\in X).
\end{equation}
Removing the identity on the vacuum preserves these conclusions.
\end{proof}

\subsection{Prescribed angular momentum and the mass derivative}\label{subsec:turning}
We write~$Kf$ for the functional~$g\mapsto K(f,g)$, with duality denoted by~$\la\cdot,\cdot\ra$. The following lemma gives a criterion for positivity on the subspace of perturbations of zero mass.

\begin{lemma}\label{lem:constraintkernel}
Let~$K$ be a bounded symmetric isomorphism from a real Hilbert space to its dual. Let~$\ell\ne0$ be a continuous linear functional. Suppose that~$Kv=b\ell$ with~$b\ne0$ and~$\ell(v)\ne0$. If~$K$ is nonnegative on~$\ker\ell$, then its restriction to~$\ker\ell$ is positive definite. In particular, positivity holds if~$n^-(K)=1$ and~$b\ell(v)<0$.
\end{lemma}
\begin{proof}
For~$f\in\ker\ell$ with~$K(f,f)=0$, the inequality~$2tK(f,g)+t^2K(g,g)\ge0$ for~$g\in\ker\ell$ and~$t\in\R$ implies~$K(f,g)=0$. Also~$K(f,v)=b\ell(f)=0$. Since every~$u$ has the decomposition
\begin{equation*}
u=\frac{\ell(u)}{\ell(v)}v+
\left(u-\frac{\ell(u)}{\ell(v)}v\right)\in\spn\{v\}\oplus\ker\ell,
\end{equation*}
we obtain~$Kf=0$ and hence~$f=0$. If~$n^-(K)=1$ and~$b\ell(v)<0$, any~$g\in\ker\ell$ with~$K(g,g)<0$ would make~$K$ negative definite on~$\spn\{v,g\}$, since~$K(v,g)=0$. This would contradict the index assumption.
\end{proof}

\begin{corollary}\label{cor:turning}
Consider the branch with prescribed angular momentum distribution in Proposition~\ref{prop:branch}. Fix~$\epsilon>0$ sufficiently small. At each~$\mu\in I$ with~$\partial_\mu M_{\mu,\epsilon}>0$, Theorems~\ref{thm:local} and~\ref{thm:nonlinear} hold with the profile~\eqref{eq:fixedmember} of that star. If~$\partial_\mu M_{\mu,\epsilon}=0$, the constrained form has an additional even zero mode.
\end{corollary}
\begin{proof}
We adapt the correction to the density derivative in Lin and Wang~\cite{LW}, retaining the integral over~$r>R_c$ in the potential. Keep~$\epsilon$ fixed, write a dot for~$\partial_\mu$, and abbreviate~$M=M_{\mu,\epsilon}$. Define
\begin{equation*}
A_2(r)=\int_r^\infty D_2(m_\rho(t),M)t^{-3}\dd t .
\end{equation*}
By~\eqref{eq:Daxis}, we have~$|A_2(r)|\le C(\int_0^1t^{-1+4\nu}\dd t+\int_1^\infty t^{-3}\dd t)$. Integration against~$A_2$ therefore defines a uniformly bounded functional on~$X$, also denoted by~$A_2$. Equations~\eqref{eq:IFT} and~\eqref{eq:lambda} give~$U=\lambda-V_\rho-\Psi$ on~$B$ for this prescription. Differentiating with respect to~$\mu$ and using~$\dot\rho=F_H'(U)\dot U$, we obtain in the fluid
\begin{equation*}
\Phi''(\rho)\dot\rho+V_{\dot\rho}
+\epsilon^2\int_r^\infty D_1(m_\rho(t),M)m_{\dot\rho}(t)t^{-3}\dd t
=\dot\lambda-\epsilon^2\dot M A_2(r).
\end{equation*}
The integrable bounds in Step~1 of Proposition~\ref{prop:branch} justify differentiation near zero, and the differentiated integrands are~$O(t^{-3})$ at infinity. Also~$\|\dot\rho\|_X^2=\int_B F_H'(U)|\dot U|^2\dd \boldsymbol{x}\le C$. We multiply by~$f\in X$ and interchange the integrals. The inner integral of~$f$ over~$\{r(\boldsymbol{x})<t\}$ equals~$m_f(t)$. Thus
\begin{equation*}
K\dot\rho=\dot\lambda\,\ell-\epsilon^2\dot M A_2,\qquad
\dot\lambda=\Lambda'(\mu)+o(1)<0 .
\end{equation*}
The estimate for~$\dot\lambda$ follows from~\eqref{eq:lambda}, the~$C^1$ parameter dependence, and~$\partial_\mu\Psi(0)=O(\epsilon^2)$, uniformly on~$I$.

Let~$K_{\rm ev}$ denote the restriction of~$K$ to the even subspace. By Lemma~\ref{lem:index}, we may set~$g=K_{\rm ev}^{-1}A_2$, where we restrict~$A_2$ to the same subspace. Then~$\|g\|_X\le C$ and~$|\ell(g)|\le\|a_\epsilon\|_2\|g\|_X\le C$. We obtain
\begin{align}
v&=\dot\rho+\epsilon^2\dot M g,\qquad Kv=\dot\lambda\,\ell,\label{eq:familyvector}\\
\ell(v)&=\dot M\big(1+\epsilon^2\ell(g)\big).\label{eq:familymass}
\end{align}
If~$\dot M>0$ and~$\epsilon$ is sufficiently small, then~$\dot\lambda\,\ell(v)<0$. Lemma~\ref{lem:constraintkernel} therefore gives positivity on even perturbations of zero mass. For~$f=f_{\rm ev}+f_{\rm od}$, reflection symmetry and~$m_{f_{\rm od}}=0$ give
\begin{equation*}
\ell(f_{\rm ev})=\ell(f),\qquad
\cQ(f)=K(f_{\rm ev},f_{\rm ev})+K(f_{\rm od},f_{\rm od})\quad(\ell(f)=0).
\end{equation*}
Lemma~\ref{lem:index} now gives~\eqref{eq:ND}. Proposition~\ref{prop:branch} and~\eqref{eq:wh} supply the other stationary assumptions. If~$\dot M=0$, then~$\dot\rho$ is even with~$\ell(\dot\rho)=0$, $K(\dot\rho,f)=0$ for all~$f\in\ker\ell$, and~$\dot\rho(0)=1$.
\end{proof}

\begin{remark}\label{rem:TPPrange}
Lin and Wang~\cite[Theorem~3.6]{LW} obtained the linear mode count for a prescribed angular momentum distribution. Their ranges of pressure exponents overlap ours for~$4/3<\gamma_0<2$ and~$6/5<\gamma_\infty<4/3$. They also imposed bounds on the asymptotic remainders. Under~\eqref{eq:P}--\eqref{eq:asymptotic} and~\eqref{eq:jstar}, fix a compact interval~$I\subset(0,\widetilde\mu)$. For sufficiently slow rotation, Corollary~\ref{cor:turning} gives conditional nonlinear stability at each~$\mu\in I$ where the mass derivative is positive. The argument on a fixed ball uses the spherical index and the differentiated equilibrium equation. In particular, it does not require the Rayleigh discriminant to be bounded away from zero at the endpoints. For~$j_*(s,q)=s^2$, \eqref{eq:Rayleigh} gives~$\Upsilon(r)=O(r^4)$ at the axis and~$\Upsilon(r)\to0$ as~$r\uparrow R_c$. For a fixed angular velocity, the linear transition can occur beyond the first mass maximum~\cite{LW}.
\end{remark}

\subsection{Polytropes and white dwarfs}\label{subsec:models}
We first prove Corollary~\ref{cor:models} when the mass of the spherical star has a positive derivative with respect to the central density. We then treat rigidly rotating polytropes near the critical exponent.

\begin{proof}[Proof of Corollary~\ref{cor:models}]
\emph{Step 1. The spherical mass derivative.}
For~$P(s)=ks^\gamma$, the spherical solution with central density one determines the whole family by scaling. Indeed, $\rho_\mu^0(\boldsymbol{x})=\mu\rho_1^0(\mu^{(2-\gamma)/2}\boldsymbol{x})$ since the enthalpy and the potential both scale by~$\mu^{\gamma-1}$. Integrating the density and rescaling the radius give
\begin{equation}\label{eq:scaling}
M^0(\mu)=M^0(1)\mu^{(3\gamma-4)/2},\qquad
R(\mu)=R(1)\mu^{(\gamma-2)/2},\qquad
\frac{M^0(\mu)}{R(\mu)}=\frac{M^0(1)}{R(1)}\mu^{\gamma-1}.
\end{equation}
These stars have finite radius for~$6/5<\gamma<2$~\cite{LZ}. Thus~$(M^0/R)'>0$ throughout and~$(M^0)'>0$ for~$\gamma>4/3$.

For the white dwarf law in~\eqref{eq:white}, write~$y=\sqrt b\,s^{1/3}$ and~$A=3a/(8b^{5/2})$. Direct integration gives
\begin{equation*}
P(s)=8A\int_0^y\frac{t^4}{\sqrt{1+t^2}}\dd t,\qquad
H(s)=\frac{3a}{b}\big(\sqrt{1+bs^{2/3}}-1\big).
\end{equation*}
This is the pressure in~\cite{LZ}, with density~$s=b^{-3/2}y^3$. The low- and high-density exponents are~$5/3$ and~$4/3$. To compare with the normalized white dwarf equation, set~$c_H=3a/b$, $c_\rho=b^{-3/2}$, and~$l^2=c_H/c_\rho$. Substitution of~$\boldsymbol{x}=l\boldsymbol{\xi}$ and~$H(\rho(\boldsymbol{x}))=c_H u(\boldsymbol{\xi})$ into the spherical equation gives
\begin{equation*}
-\Delta_{\boldsymbol{\xi}} u=4\pi (u^2+2u)^{3/2}\quad(u>0),\qquad
M^0(\mu)=c_\rho l^3 M_{\rm n}(H(\mu)/c_H).
\end{equation*}
Here~$M_{\rm n}$ denotes the mass as a function of the central enthalpy for the normalized equation. Since~$\int_0^1(u^2+2u)^{3/2}u^{-4}\dd u=\infty$, Makino's criterion~\cite{Makino} gives finite radius, as Strauss and Wu~\cite{SW} observed. They also proved that~$M_{\rm n}'(u)>0$ for every central enthalpy~$u>0$. Thus~$(M^0)'(\mu)=c_\rho l^3 M_{\rm n}'(H(\mu)/c_H)H'(\mu)/c_H>0$. Since~$\gamma_0=5/3$ and~$(M^0)'$ is positive on~$(0,\infty)$, the mass-radius ratio criterion of Lin and Zeng~\cite{LZ} gives~$(M^0/R)'>0$ for all~$\mu>0$.

\emph{Step 2. Positive mass derivative.}
For the white dwarf law and for polytropes with~$4/3<\gamma<2$, the continuous derivative~$(M^0)'$ has a positive minimum on~$I$. By Proposition~\ref{prop:branch}, we have
\begin{equation*}
\sup_{\mu\in I}|\partial_\mu M_{\mu,\epsilon}-(M^0)'(\mu)|
\le |B|\sup_{\mu\in I}\|\partial_\mu\rho_{\mu,\epsilon}-\partial_\mu\rho_\mu^0\|_\infty
\longrightarrow0 .
\end{equation*}
Corollary~\ref{cor:turning} now applies to the branch with prescribed angular momentum distribution. For rigid rotation, we write~$\rho=\rho_{\mu,\epsilon}$ and~$c=(N\rho)(0)-H(\mu)$. In the fluid,~\eqref{eq:IFT} yields
\begin{equation}\label{eq:rigidinside}
H(\rho)+V_\rho=-c+\epsilon^2r^2/2,\qquad
c\longrightarrow M^0/R,\quad \partial_\mu c\longrightarrow (M^0/R)' .
\end{equation}
The corresponding vacuum extension in~\eqref{eq:W} is
\begin{equation*}
\Psi(r)=
\begin{cases}
\epsilon^2(R_c^2-r^2/2),&0\le r\le R_c,\\
\epsilon^2R_c^4/(2r^2),&r>R_c .
\end{cases}
\qquad \lambda=\epsilon^2 R_c^2-c .
\end{equation*}
Since~$\partial_\mu\rho=F_H'(U)\partial_\mu U$, the density derivative vanishes in vacuum and belongs to~$X$ by the weighted estimate in the proof of Corollary~\ref{cor:turning}. Following Lin and Wang~\cite{LW}, we differentiate at fixed angular velocity. At each point with~$U>0$, \eqref{eq:rigidinside} gives~$\Phi''(\rho)\partial_\mu\rho+V_{\partial_\mu\rho}=-\partial_\mu c$. Thus
\begin{equation*}
\mathfrak h_\rho(\partial_\mu\rho,f)=-(\partial_\mu c)\ell(f),\qquad
\mathfrak h_\rho(\partial_\mu\rho,\partial_\mu\rho)
=-(\partial_\mu c)\partial_\mu M_{\mu,\epsilon}<0 .
\end{equation*}
By Lemmas~\ref{lem:index} and~\ref{lem:constraintkernel}, $\mathfrak h_\rho$ is positive on nonzero even perturbations of zero mass. Its odd kernel is~$\spn\{h\}$, and the rotational term is nonnegative and vanishes on~$h$. This proves~\eqref{eq:ND} for the full form on~$\cT_L$.

\emph{Step 3. Rigid rotation at~$\gamma=4/3$.}
At~$\gamma=4/3$, the spherical mass derivative vanishes. For a rigidly rotating star at this exponent, the mass-preserving dilation in Wang~\cite{Wang24} gives a negative direction for~$\mathfrak h_\rho$. Wang~\cite{Wang26} used this direction to prove strict positivity of the reduced form modulo vertical translations for slow uniform rotation. We compute the dilation term for general~$\gamma$ on the unrestricted density space. For a polytrope, let
\begin{equation*}
\beta=\frac{2-\gamma}{2},\qquad
\rho_t(\boldsymbol{x})=t\rho(t^\beta \boldsymbol{x}),\quad
d=\left.\partial_t\rho_t\right|_{t=1}=\rho+\beta \boldsymbol{x}\cdot\nabla\rho,\quad
I_2=\int_{\R^3} r^2\rho\dd \boldsymbol{x} .
\end{equation*}
We use the dilation direction~$d$ in the unrestricted density form. We have~$d\in X$ because~$\Phi''(\rho)d=P'(\rho)+\beta \boldsymbol{x}\cdot(\epsilon^2r \boldsymbol{e}_r-\nabla V_\rho)$ is bounded in the fluid and~$d\in L^1$. For fixed~$\boldsymbol{x}$ in the fluid and~$t$ close to one,
\begin{align*}
H(\rho_t(\boldsymbol{x}))+V_{\rho_t}(\boldsymbol{x})
&=t^{\gamma-1}\big(H(\rho)+V_\rho\big)(t^\beta \boldsymbol{x})
=-c t^{\gamma-1}+\epsilon^2 t r^2/2 .
\end{align*}
Here~$V_{\rho_t}(\boldsymbol{x})=t^{1-2\beta}V_\rho(t^\beta \boldsymbol{x})$ by a change of variables. We may differentiate since~$\rho\in C_c^1$ and the supports of~$\rho_t$ lie in a fixed ball for~$t$ near one. Hence
\begin{align}
\mathfrak h_\rho(d,f)&=-(\gamma-1)c\ell(f)+\tfrac12\epsilon^2\int_{\Omega_\rho} r^2f\dd \boldsymbol{x},\label{eq:dilate}\\
D_*:=-\mathfrak h_\rho(d,d)
&=\frac{(\gamma-1)(3\gamma-4)}2 cM-\frac{5\gamma-8}{4}\epsilon^2 I_2 .\label{eq:dilationcost}
\end{align}
Indeed, $\int_{\R^3}\rho_t\dd \boldsymbol{x}=t^{1-3\beta}M$ and~$\int_{\R^3} r^2\rho_t\dd \boldsymbol{x}=t^{1-5\beta}I_2$.

We apply the comparison of Cheng, Lin, and Wang~\cite{CLW} with our normalization of cylindrical mass. Here and below~$\Sigma(r)=\int_\R\rho(r,z)\dd z$, so~$I_2=2\pi\int_0^{R_c}r^3\Sigma(r)\dd r$. For~$f\in\cT_L$, let~$\mathfrak r(f)=\cQ(f)-\mathfrak h_\rho(f,f)$. Since~$m_f(0)=m_f(R_c)=0$, integration by parts and~\eqref{eq:rigidder} give
\begin{align*}
\int_{\Omega_\rho} r^2 f\dd \boldsymbol{x}&=-2\int_0^{R_c}r m_f(r)\dd r,\qquad
\mathfrak r(f)=\frac{2\epsilon^2}{\pi}\int_0^{R_c}\frac{m_f(r)^2}{r\Sigma(r)}\dd r,\\
|\mathfrak h_\rho(d,f)|^2
&\le\epsilon^4\int_0^{R_c}r^3\Sigma(r)\dd r
                    \int_0^{R_c}\frac{m_f(r)^2}{r\Sigma(r)}\dd r
=\frac{\epsilon^2 I_2}{4}\mathfrak r(f).
\end{align*}
Suppose~$D_*>\epsilon^2 I_2/4$. Put~$g=f+D_*^{-1}\mathfrak h_\rho(d,f)d\in X$. Only~$f$ is required to have zero mass. Then~$\mathfrak h_\rho(d,g)=0$. Since~$\mathfrak h_\rho$ has index one and is negative on the dilation direction, it is nonnegative on the orthogonal complement of~$d$ with respect to this form. By polarization, any zero of the restricted form is orthogonal to that complement and also to~$d$, so it belongs to~$\ker\mathfrak h_\rho$. We obtain
\begin{align}
\cQ(f)
&=\mathfrak h_\rho(g,g)+\mathfrak r(f)-D_*^{-1}|\mathfrak h_\rho(d,f)|^2\notag\\
&\ge\mathfrak h_\rho(g,g)
+\left(1-\frac{\epsilon^2 I_2}{4D_*}\right)\mathfrak r(f).\label{eq:rigidgap}
\end{align}
At~$\gamma=4/3$, $D_*=\epsilon^2 I_2/3$, so the coefficient in~\eqref{eq:rigidgap} is~$1/4$. Equality~$\cQ(f)=0$ forces~$\mathfrak r(f)=0$, hence~$\mathfrak h_\rho(d,f)=0$ and~$f=g\in\spn\{h\}$. Conversely, \eqref{eq:exactkernel} and~$m_h=0$ give~$\cQ(h)=0$.

\emph{Step 4. Exponents below~$4/3$.}
For the continuity of the equilibria with respect to~$\gamma$, see Wang~\cite{Wang26}. For fixed~$k>0$, the inverse enthalpy of a polytrope is
\begin{equation*}
F_{H,\gamma}(u)=\left(\frac{\gamma-1}{k\gamma}u_+\right)^{1/(\gamma-1)},\qquad
u_+=\max\{u,0\}.
\end{equation*}
It is jointly~$C^1$ in~$(u,\gamma)$ near~$\gamma=4/3$. In fact, for~$n=1/(\gamma-1)$ in a compact subinterval of~$(1,\infty)$ the derivatives with respect to~$u$ and~$\gamma$ near~$u=0^+$ are bounded by~$C u^{n-1}$ and~$C u^n(1+|\log u|)$, respectively. Thus the implicit function argument of Proposition~\ref{prop:branch} applies with~$\gamma$ as an additional parameter. The convergence of the weights in Lemma~\ref{lem:index} and the estimates for~\eqref{eq:W} hold in a joint neighborhood of~$(\epsilon,\gamma)=(0,4/3)$, uniformly on~$I$.

Choose a closed parameter rectangle~$0\le\epsilon\le\epsilon_0$, $4/3-\eta_0\le\gamma\le4/3$ in this neighborhood with~$0<\eta_0<2/15$. Compactness and positivity give constants~$I_*>0$ and~$B_*>0$ such that~$I_2\ge I_*$ and~$0<cM\le B_*$ throughout the rectangle for~$\mu\in I$. Set~$\delta=4/3-\gamma$. By~\eqref{eq:dilationcost}, we have
\begin{align*}
D_*-\frac{\epsilon^2 I_2}{4}
&=-\frac32(\gamma-1)cM\delta
       +\frac{7-5\gamma}{4}\epsilon^2 I_2\\
&\ge -\frac{B_*}{2}\delta+\frac{I_*}{12}\epsilon^2 .
\end{align*}
Taking~$c_I=I_*/(6B_*)$ and~$\epsilon_I=\min\{\epsilon_0,\sqrt{\eta_0/c_I}\}$ makes the lower bound strictly positive throughout~\eqref{eq:interval}. Thus~\eqref{eq:rigidgap} gives~\eqref{eq:ND}, and Theorems~\ref{thm:local} and~\ref{thm:nonlinear} apply to each equilibrium in this interval. Wang~\cite{Wang26} proved spectral stability in a left neighborhood of~$4/3$ for each fixed small~$\epsilon>0$. We obtain conditional nonlinear orbital stability throughout the interval in~\eqref{eq:interval}, with the same constant~$c_I$ for all~$\mu\in I$.
\end{proof}

\paragraph{Funding.}
The author was supported in part by the National Natural Science Foundation of China (No.~12501290), the Science and Technology Innovation Program of Hunan Province (No.~2026RC3168), the Natural Science Foundation of Hunan Province (No.~2025JJ60068), the Scientific Research Fund of the Hunan Provincial Education Department (No.~25B0150), the 111 Project (No.~D23017), and the Program for Science and Technology Innovative Research Teams in Higher Educational Institutions of Hunan Province, China.

\paragraph{Competing interests.}
The author declares no competing interests.

\paragraph{Data availability.}
No datasets were generated or analyzed in this study.

\paragraph{Methods and use of AI.}
The author used OpenAI's ChatGPT and Codex to search the literature, compare hypotheses and normalizations, develop arguments, and check proof steps.

\paragraph{AI use declaration.}
The author also used ChatGPT and Codex to draft and revise the English text, format references, and prepare the \LaTeX{} source. Lean~4.37.1 verified selected inequalities and steps in the proofs of Theorems~\ref{thm:nonlinear} and~\ref{thm:onesided}, with the analytical results taken as hypotheses. The author takes full responsibility for the content of this article.

\end{document}